\documentclass[11pt, a4paper]{article}
\usepackage{amsmath, amsfonts, amssymb, amscd, amsthm, mathdots, mathrsfs, dsfont}
\usepackage{titlesec}
\usepackage{fancyhdr}
\usepackage{fullpage}
\usepackage[colorlinks, urlcolor=black]{hyperref}
\hypersetup{citecolor=blue, linkcolor=blue}
\usepackage{mathabx}

\newcommand{\A}{\mathbb{A}}
\newcommand{\C}{\mathbb{C}}
\newcommand{\F}{\mathbb{F}}

\newcommand{\Q}{\mathbb{Q}}
\newcommand{\R}{\mathbb{R}}
\newcommand{\Z}{\mathbb{Z}}

\DeclareMathOperator{\Ad}{Ad}

\DeclareMathOperator{\End}{End}
\DeclareMathOperator{\Frob}{Frob}
\DeclareMathOperator{\Gal}{Gal}
\DeclareMathOperator{\GL}{GL}
\DeclareMathOperator{\GO}{GO}
\DeclareMathOperator{\GSp}{GSp}
\DeclareMathOperator{\GU}{GU}

\DeclareMathOperator{\HT}{HT}
\DeclareMathOperator{\Ind}{Ind}
\DeclareMathOperator{\SL}{SL}
\DeclareMathOperator{\SO}{SO}
\DeclareMathOperator{\PGSp}{PGSp}
\DeclareMathOperator{\PGL}{PGL}
\DeclareMathOperator{\PSp}{PSp}
\DeclareMathOperator{\Sp}{Sp}
\DeclareMathOperator{\std}{std}
\DeclareMathOperator{\Sym}{Sym}

\titleformat{\section}[hang]
{\normalfont\filright\large}{\thesection . }{0pt}
{\upshape\bfseries}

\titleformat{\subsection}[hang]
{\itshape\filright}{\thesubsection . }{0pt}
{\bfseries}

\titleformat{\subsubsection}[hang]
{\itshape}{\thesubsubsection \ - }{0pt}
{}

\newtheorem{theorem}{Theorem}[section]
\newtheorem{proposition}[theorem]{Proposition}

\newtheorem{corollary}[theorem]{Corollary}
\newtheorem{lemma}[theorem]{Lemma}

\theoremstyle{definition}
\newtheorem{definition}{Definition}[section]

\theoremstyle{remark}

\title{Large residual images of six-dimensional essentially self-dual automorphic Galois representations of level one}
\author{\small M. Bocardo-Gaspar, Marcos Castro \& Adrián Zenteno}
\date{\today}
\begin{document}

\maketitle

\begin{abstract}

In this paper we study the residual images of the Galois representations $\rho_{\pi,\lambda}$ associated with level-one regular algebraic essentially self-dual cuspidal automorphic representations $\pi$ of ${\rm GL}_6(\mathbb{A}_\mathbb{Q})$. We show that these Galois representations are symplectic and that, if $\pi$ is genuine (i.e., up to twist, neither a symmetric-fifth lift nor a tensor-product lift), their projective residual images are $\PSp_6(k_0)$ or $\PGSp_6(k_0)$ for all but finitely many residual places $\lambda$, where $k_0=k_0(\lambda)$ is the minimal projective field of definition.

The proof combines Hui's residual irreducibility theorem with the classification of maximal subgroups of finite symplectic groups. The level-one hypothesis and tame inertia arguments reduce the problem to the symmetric-power and tensor-product cases, both of which are studied through two-dimensional Galois representations of $\mathbb{Q}$. While the odd residual factors are treated using Serre's modularity theorem, the even case arising in the tensor-product setting requires
a passage to characteristic zero, where we use results of Patrikis and Calegari to overcome the parity obstruction.

Finally, we give a practical criterion for genuineness in terms of Hodge-Tate weights and apply it to the seven level-one symplectic automorphic representations of motivic weight $23$ classified by Chenevier-Ta\"ibi, obtaining ${\rm PGSp}_6(\mathbb{F}_\ell)$ as their projective residual image for all sufficiently large primes $\ell$.

\end{abstract}


\section{Introduction}\label{sec:intro}

Let $G_\Q:=\Gal(\overline{\Q}/\Q)$ be the absolute Galois group of $\Q$ and let $\pi$ be a regular algebraic, essentially self-dual, cuspidal (RAESDC) automorphic
representation of $\GL_n(\A_\Q)$. It is known (see \cite[\S2.1]{BLGGT}) that there exists a compatible system $\mathcal R_\pi=\{\rho_{\pi,\lambda}\}_\lambda$ of continuous semisimple Galois representations
\[
 \rho_{\pi,\lambda}:G_\Q\longrightarrow\GL_n(E_\lambda)
\]
associated to $\pi$, where $E$ is a suitable number field and $\lambda$ runs through its finite places, such that the Frobenius eigenvalues and the Satake parameters of $\pi$ match, up to normalization, at almost all primes. We denote by $\bar\rho_{\pi,\lambda}$ the semisimplified reduction of $\rho_{\pi,\lambda}$ modulo $\lambda$, and by $\bar\rho_{\pi,\lambda}^{\mathrm{proj}}$ its projectivization.

A folklore conjecture, known as the \emph{large image conjecture}, predicts that the images of the residual representations $\bar\rho_{\pi,\lambda}$ should be as large as possible for almost all $\lambda$ (i.e., all but finitely many), unless there is an automorphic reason for them to be smaller. The origins of this conjecture can be traced back to the work of Serre on elliptic curves and to the work of Ribet \cite{Ribet1975} on Galois representations attached to classical modular forms of level one. The latter result was subsequently extended to classical modular forms of arbitrary level by Momose and Ribet \cite{Momose1981,Ribet1985}, and to Hilbert modular forms by Dimitrov \cite{Dimitrov}. In these cases, complex multiplication is the only automorphic obstruction to large images.

In higher dimensions, the automorphic obstructions to large residual images become more diverse and are closely related to Langlands functoriality. For instance, in dimension three, self-dual cuspidal automorphic representations arise, up to twist, as adjoint lifts from $\GL_2$ \cite{RamakrishnanGL3}. In dimension four, large image results for Galois representations attached to genuine automorphic representations of $\GSp_4$ have been obtained by several authors (see, for example, \cite{Dieulefait2001,DieulefaitZenteno,Weiss2022,KumarKumariWeiss}). In this setting, symmetric-cube lifts and automorphic inductions are among the automorphic obstructions to large images. In dimension five, the large image conjecture for RAESDC automorphic representations over $\Q$ has essentially been established in \cite{Zenteno2023}.

In this paper we study the large image conjecture for level-one RAESDC automorphic representations $\pi$ of $\GL_6(\A_\Q)$. We first show that, in this setting, the associated Galois representations are necessarily symplectic (Proposition~\ref{prop:automatic-symplectic}). We will say that $\pi$ is \emph{genuine} if its unitary normalization $\pi^\circ$ is neither a symmetric-fifth lift $\Sym^5(\pi_f)$ nor a tensor-product lift $\pi_{f_1}\boxtimes\Sym^2(\pi_{f_2})$, where $f,f_1,f_2$ are level-one cuspidal eigenforms (see Definition~\ref{def:genuine}). Our main result (Theorem~\ref{thm:genuine}) states that, if $\pi$ is genuine, then for all but finitely many $\lambda$, the projective residual image $\bar\rho_{\pi,\lambda}^{\mathrm{proj}}(G_\Q)$ is conjugate to one of the groups
\[
 \PSp_6(k_0)\qquad\text{or}\qquad\PGSp_6(k_0),
\]
where $k_0=k_0(\lambda)$ is the minimal projective field of definition.

Unlike the symmetric-power obstruction, which already appears in lower dimensions, the tensor-product obstruction requires a substantially different approach. Indeed, absolute irreducibility of the residual representations does not rule out a tensor decomposition of type $2\times 3$. In previous constructions of compatible systems with large residual images, such difficulties are avoided by prescribing suitable local components at auxiliary primes, in particular supercuspidal ones (see, for example, \cite{KhareLarsenSavin,ADSW,Zenteno2019}). Since these conditions require ramification at auxiliary primes, this strategy is not available at level one. Instead, we show that the occurrence of tensor decompositions for infinitely many residual places has a functorial explanation.

The level-one hypothesis in this work should be regarded as a simplifying, but nevertheless arithmetically interesting, assumption. Besides ensuring the symplecticity of the associated Galois representations, it allows us to rule out the imprimitive and extension-field cases and to establish the connectedness of the algebraic monodromy groups. In particular, the exclusion of the imprimitive case allows us to work entirely with two-dimensional Galois representations over $\Q$, rather than over proper extensions of $\Q$, and hence to exploit the full strength of Serre's modularity theorem. Moreover, the absence of ramification away from $\ell$ ensures that the modular forms arising from this theorem are of level one.

Let us briefly describe the main ideas of the proof. First, we combine Hui's residual irreducibility theorem \cite{Hui} with the classification of maximal subgroups of finite symplectic groups \cite{BHRD}. The level-one hypothesis and the description of the action of tame inertia provided by Fontaine-Laffaille theory allow us to reduce the problem to the symmetric-power and tensor-product cases. As in \cite{Dieulefait2001,DieulefaitZenteno}, our main strategy is to use Tate's lifting theorem and Serre's modularity theorem to relate the odd two-dimensional residual factors to a finite set of modular forms. Then, the compatibility of the system allows us to recover the corresponding factorization in characteristic zero.
However, in the tensor-product case, while the first factor is necessarily odd, the second one may a priori be even. To overcome this parity obstruction, we use
a relation among the Frobenius eigenvalues and the connectedness of the algebraic monodromy groups to recover a tensor decomposition in characteristic zero.
We then use Patrikis's results on geometric lifts \cite{Patrikis} and Calegari's results on even Galois representations \cite{CalegariFMII}, together with the level-one
hypothesis, to obtain a residual tensor decomposition with both factors odd. This brings us back to the setting in which Serre's modularity theorem applies. Finally, Langlands functoriality allows us to identify the automorphic origin of these factorizations.

As an application of our main result, we give a practical criterion for genuineness in terms of the Hodge-Tate weights of the associated Galois representations (Proposition~\ref{prop:genuine-criterion}). In particular, we show that every level-one RAESDC automorphic representation of $\GL_6(\A_\Q)$ for which the amplitude of the Hodge-Tate weights is less than $37$ is genuine (Corollary~\ref{cor:small-weight}). 
This applies to the seven level-one regular algebraic cuspidal automorphic representations of $\PGL_6/\Q$ of motivic weight $23$ classified by Chenevier-Ta\"ibi \cite{ChenevierTaibi}. Furthermore, by establishing the rationality of these representations in their motivic normalization, we are able to determine their projective residual images precisely: for all sufficiently large primes $\ell$, these images are isomorphic to $\PGSp_6(\F_\ell)$ (Corollary~\ref{cor:seven-PGSp}).

It would be interesting to extend the results of this paper to arbitrary level. In that setting, orthogonal Galois representations may also occur, and the notion of genuineness should be enlarged to take into account additional functorial constructions, such as automorphic induction. Moreover, several of our arguments rely
essentially on the level-one hypothesis and would require new ideas. Nevertheless, the guiding principle remains the same: the failure of large residual images
for infinitely many $\lambda$ should be explained by the functorial origin of the automorphic representation.


\section{Preliminaries on automorphic representations}\label{sec:automorphic-prelim}

In this section we will review some facts about regular algebraic, essentially self-dual, cuspidal automorphic representations of $\GL_n(\A_\Q)$ and the Galois representations associated to them.


\subsection{Galois representations}

A cuspidal automorphic representation $\pi$ of $\GL_n(\A_{\Q})$ is \emph{regular algebraic essentially self-dual cuspidal} (RAESDC) if it is regular algebraic in the sense of Clozel \cite[Definition 1.8]{Clozel1990} and there is an algebraic Hecke character $\eta$ of $\Q$ such that
\[
 \pi^\vee\simeq\pi\otimes\eta.
\]

Let $a=(a_1,\ldots,a_n) \in \Z^n$ such that $a_1\geq\cdots\geq a_n$ and let $\Xi_a$ be the irreducible algebraic representation of $\GL_n$ of highest weight $a$. We say that $\pi$ has weight $a$ if $\pi_\infty$ has the same infinitesimal character as $\Xi_a^\vee$. Moreover, we say that $\pi$ has \emph{level-one} if $\pi_p$ is unramified for each prime $p$.

Thanks to the work of Bellaiche, Caraiani, Chenevier, Clozel, Harris, Kottwitz, Labesse, Shin, Taylor and several others \cite[\S2.1]{BLGGT} \cite[\S4]{Hui}, we can associate compatible systems of Galois representations to level-one RAESDC automorphic representations of $\GL_n(\A_{\Q})$ as follows.

\begin{theorem}\label{thm:galois-system}
Let $\pi$ be a level-one RAESDC cuspidal automorphic representation of $\GL_n(\A_{\Q})$ of weight $a=(a_1,\ldots,a_n)$. Then, there is a number field $E$ and a $E$-rational compatible system $ \mathcal R_\pi$ of semi-simple
Galois representations
\[
 \rho_{\pi,\lambda}:G_{\Q} \longrightarrow \GL_n(E_\lambda)
\]
unramified outside the set of primes $\lambda$ dividing $\ell$ and such that the following properties are satisfied.
\begin{enumerate}
\item $ \rho_{\pi,\lambda}$, restricted to a decomposition group at $\ell$, is crystalline.
\item The Hodge-Tate weights of $\rho_{\pi,\lambda}$ are
\[
 \HT(\rho_{\pi,\lambda})=\{a_i+n-i:1\leq i\leq n\}.
\]
In particular they are $n$ distinct integers and independent of $\lambda$.
\item For $p\ne\ell$ and an a fixed isomorphism $\iota:\overline{\Q}_\ell\simeq\C$ compatible with $\lambda$, local--global compatibility gives
\[
 \iota\,\operatorname{WD}(\rho_{\pi,\lambda}|_{G_{\Q_p}})^{F\text{-ss}}
 \simeq\operatorname{rec}_p\bigl(\pi_p^\vee\otimes
 |\det|_p^{(n-1)/2}\bigr),
\]
where reciprocity sends uniformizers to geometric Frobenius.  
\end{enumerate}
\end{theorem}

Throughout this paper, we adopt the convention that the $\ell$-adic cyclotomic character $\chi_\ell$ has Hodge-Tate weight $1$, so that Deligne's Galois representation $\rho_f$ attached to a classical cuspidal eigenform $f$ of weight $k\geq 2$ has Hodge-Tate weights $\{0,k-1\}$ \cite{Deligne}. Twisting $\rho_{\pi,\lambda}$ by $\chi_\ell^{-a_n}$ moves its Hodge-Tate weights to $[0,h]$, where $h=a_1-a_n+n-1$. The resulting representation lies in the Fontaine-Laffaille range, for $\ell>h+1$ and its residual tame inertia characters are described by fundamental characters and Hodge-Tate weights \cite[Th\'eor\`eme~5.3]{FontaineLaffaille}; see also \cite[\S4.1]{Hui}.


\subsection{Functorial constructions}\label{sub:Funtorial}

There are several ways of constructing automorphic representations of higher degree from those of lower degree. Of particular interest to us are symmetric power lifts of automorphic representations of $\GL_2$ and functorial tensor products. We briefly recall these constructions, their Galois counterparts, and the corresponding Hodge–Tate weight formulas.

Recall that every level-one RAESDC automorphic representation of \(\mathrm{GL}_2(\mathbb A_{\mathbb Q})\) arises, up to a twist by a power of the norm character, from a holomorphic cuspidal Hecke eigenform of level-one and weight \(k\geq 2\). One of the classical instances of Langlands functoriality is the $m$-th symmetric power lift
\[
\operatorname{Sym}^{m}:\mathrm{GL}_{2}
\longrightarrow \mathrm{GL}_{m+1}.
\]
In \cite[Theorem A]{NewtonThorneI}, Newton and Thorne proved the existence and cuspidality of all symmetric power lifts of level-one cuspidal holomorphic Hecke eigenforms. In this paper, we will be particularly concerned with the cases $m=2$ and $m=5$, which were in fact previously established by Gelbart and Jacquet \cite{GelbartJacquet}, and by Clozel, Dieulefait and Thorne \cite{ClozelThorneII, Dieulefait} respectively. 
On the Galois side, if $\rho_{\pi,\lambda}$ is the Galois representation associated to a level-one RAESDC automorphic representation $\pi$ of $\GL_2(\A_{\Q})$, the corresponding construction is the $m$-th symmetric power $\Sym^m(\rho_{\pi,\lambda})$. Then, if $\HT(\rho_{\pi,\lambda})=\{x,y\}$, we have
\[
 \HT(\Sym^m (\rho_{\pi,\lambda}) )=\{(m-j)x+jy:0\leq j\leq m\}.
\]

Another instance of Langlands functoriality is the tensor product lift
\[
 \boxtimes:\GL_2\times\GL_3\longrightarrow\GL_6,
\]
established by Kim and Shahidi \cite[Theorem~A]{KimShahidi}. This lift associates to a pair of cuspidal automorphic representations $\sigma$ and $\tau$ of $\GL_2(\A_\Q)$ and $\GL_3(\A_\Q)$, respectively, an automorphic representation $\sigma\boxtimes\tau$ of $\GL_6(\A_\Q)$, which need not be cuspidal.
Of particular interest to us is the lift corresponding to
\[
 \operatorname{Std}\otimes\Sym^2(\operatorname{Std}):
 \GL_2\times\GL_2\longrightarrow\GL_6,
\]
where $\operatorname{Std}$ denotes the standard representation of $\GL_2$. This gives rise to automorphic representations of the form
\[
 \pi_1\boxtimes\Sym^2(\pi_2),
\]
where $\pi_1$ and $\pi_2$ are level-one RAESDC automorphic representations of $\GL_2(\A_\Q)$.
On the Galois side, the corresponding construction is, up to a Tate twist,
\[
 \rho_{\pi_1,\lambda}\otimes\Sym^2(\rho_{\pi_2,\lambda}).
\]
If $\HT(\rho_{\pi_1,\lambda})=\{x_1,x_2\}$ and $\HT(\rho_{\pi_2,\lambda})=\{y_1,y_2\}$, then
\[
 \HT\bigl(\rho_{\pi_1,\lambda}\otimes
 \Sym^2(\rho_{\pi_2,\lambda})\bigr)
 =
 \{x_i+2y_1,\ x_i+y_1+y_2,\ x_i+2y_2:i=1,2\}.
\]

These two functorial constructions will play a central role in our study of the images of Galois representations associated with level-one RAESDC automorphic representations of $\GL_6(\A_\Q)$. See \cite[\S2.2]{ChenevierTaibi} for details.


\section{Study of the images}

Let $\pi$ be a level-one RAESDC automorphic representation of $\GL_6(\A_\Q)$ and let $\{\rho_{\pi,\lambda}\}_\lambda$ be its associated compatible system of Galois representations as in Theorem \ref{thm:galois-system}. We denote by $\overline{\rho}_{\pi,\lambda}$ the semisimplified reduction of $\rho_{\pi,\lambda}$ and by $\overline{\rho}_{\pi,\lambda}^{\mathrm{proj}}$ its projectivization. 


\subsection{Symplectic image}\label{sec:automatic}

Our first step is to show that all the Galois representations in the compatible system associated with $\pi$ are symplectic. To this end, we will work with the unitary normalization of $\pi$, instead of the algebraic normalization used for attach Galois representations. In particular, this normalization is convenient for the self-dual signs and real Langlands parameters. 

The unitary normalization of a level-one RAESDC automorphic representation $\pi$ of $\GL_6(\A_\Q)$, is the uniquely determined twist
\[
\pi^\circ=\pi\otimes \vert \det \vert ^{t_\pi} \quad t_{\pi} \in \R
\] 
which is unitary (equivalently its central character is unitary). Since $\pi$ is of level-one, its unitary normalization has two useful properties: $\pi^\circ$ has trivial central character and is self-dual. 

\begin{lemma}\label{lem:selfdual-normalization}
If $\pi$ is a level-one RAESDC cuspidal automorphic representation of $\GL_6(\A_{\Q})$, then $\omega_{\pi^\circ} = 1$ and $(\pi^\circ)^\vee \simeq \pi^\circ$.
\end{lemma}

\begin{proof}
Indeed, every Hecke character of $\Q$ unramified at all finite primes factors through the positive real norm. As the central character of $\pi$ is algebraic, it is an integral power of the real norm and the unitary twist cancels this exponent, then $\pi^\circ$ has trivial central character. By essential self-duality of $\pi$, we have
\[
 (\pi^\circ)^\vee
 \simeq \pi^\vee\otimes|\det|^{-t_\pi}
 \simeq \pi^\circ\otimes\eta^\circ,
\]
where $\eta^\circ=\eta|\cdot|^{-2t_\pi}$. Then, as at each prime both sides are unramified, compatibility of Local Langlands with twisting implies that $\eta^\circ$ is unramified there. Taking central characters gives $(\eta^\circ)^6=1$, hence $\eta^\circ=1$. Thus $\pi^\circ$ is self-dual.
\end{proof}

Now, let $W_{\mathbf R}:= \C^\times\sqcup j\C^\times$ (resp. $W_\C := \C^\times$) be the Weil groups of $\R$ (resp. of $\C$) and and $\epsilon: W_\R \rightarrow \{ \pm 1 \}$ be the sign character which has kernel  $W_{\C}$. For $m\geq1$ set
\[
 I_m=\Ind_{W_{\C}}^{W_{\mathbf R}} \bigl(z\longmapsto(z/|z|)^m\bigr).
\]
This is a two-dimensional irreducible self-dual representation which has a symmetric invariant form if $m$ is even and an alternating invariant form if $m$ is odd. Indeed, on a suitable basis, the restriction of $I_m$ to $W_{\C}$ is diagonal with characters $(z/|z|)^m$ and $(z/|z|)^{-m}$, while
\[
 I_m(j)=\begin{pmatrix}0&(-1)^m\\1&0\end{pmatrix}.
\]
Since an invariant bilinear form is, up to scalar, represented by
\[
 B_m=\begin{pmatrix}0&1\\(-1)^m&0\end{pmatrix}.
\]
It is symmetric when $m$ is even and alternating when $m$ is odd. Additionally, as the determinant is trivial on $W_{\C}$ and takes the value $(-1)^{m+1}$ on $j$, we obtain the following useful  formula
\[
 \det I_m=\epsilon^{m+1}.
\]

By the Langlands correspondence for $\GL_6(\R)$, the archimedean component $\pi_\infty^\circ$ of $\pi^\circ$ determines, up to conjugacy, an admissible homomorphism
$\varphi_{\pi_\infty^\circ}:W_{\mathbf R}\rightarrow\GL_6(\C)$,
known as the real Langlands parameter of $\pi^\circ$. In our case, this parameter is a sum of two-dimensional irreducible blocks $I_m$: self-duality pairs the nonzero weights and regularity excludes a zero weight in even dimension \cite[\S2]{ChenevierTaibi}. 

According to Arthur \cite{Arthur} \cite[\S2.2]{ChenevierTaibi}, for self-dual cuspidal automorphic representations, this parameter is exactly one of two types: orthogonal (if it preserves a nondegenerated symmetric form) or symplectic (if it preserves a nondegenerated alternating form). Then we have the following result.

\begin{proposition}
\label{prop:automatic-symplectic}
If $\pi$ is a level-one RAESDC automorphic representation of $\GL_6(\A_{\Q})$ of weight $a = (a_1, \ldots, a_6)$, then $\pi^\circ$ is of symplectic type. Moreover, after enlarging the coefficient field $E$ if necessary, the Galois representations $ \rho_{\pi,\lambda}$ can be realized as
\[
 \rho_{\pi,\lambda}:G_{\Q}\longrightarrow\GSp_6(E_\lambda)
\]
for all $\lambda$, and the similitude is $\mu_\lambda=\chi_\ell^w$, where $w=a_1+a_6+5$.
\end{proposition}

\begin{proof}
From Clozel's purity lemma \cite[Lemme~4.9]{Clozel1990}, we have that there exists an integer $\omega$ such that $a_i+a_{7-i}=\omega$ for all $i=1,\ldots,6$, and the unitary twist is $\vert \det \vert^{\omega/2}$. Then, the infinitesimal character of $\pi^\circ_\infty$ has weights
\[
 \left\{\pm\frac{m_1}{2},\pm\frac{m_2}{2},  \pm\frac{m_3}{2}\right\},
\]
where $m_i=a_i-a_{7-i}+7-2i$, and regularity \cite[\S2.2]{ChenevierTaibi} implies that the real Langlands parameter of $\pi^\circ_\infty$ is of the form
\[
\varphi_{\pi_\infty^\circ} = I_{m_1}\oplus I_{m_2}\oplus I_{m_3},
\]
with $m_1>m_2>m_3>0$. Given the form of the $m_i$, they all have the same parity $\omega+1$. Since $\det I_m=\epsilon^{m+1}$, three even indices would contradict the trivial central character of $\Pi$. Thus $m_i$ are odd and $I_{m_{i}}$, then $\varphi_{\pi_\infty^\circ}$, preserves a nondegenerated alternating form
and $\pi^\circ$ is regular algebraic of symplectic type. Applying the results of Bella\"iche and Chenevier \cite[Theorem~1.2 and Corollary~1.3]{BellaicheChenevier}, in the formulation of \cite[Theorem~2.1.1(1)]{BLGGT}, to $(\pi^\circ,1)$, we have that the associated Galois representations admit a totally odd polarization with multiplier $\chi_\ell^{-5}$ in their convention (in our dual convention its multiplier is $\chi_\ell^5$). Since $\chi_\ell^{-5}(c)=-1$ for the complex conjugation $c$, the corresponding pairing is alternating \cite[\S2.1, p.~535]{BLGGT}. The equations defining the pairing are linear over $E_\lambda$. Since $E_\lambda$ is infinite and nondegeneracy is a nonempty Zariski-open condition, the pairing may be chosen over $E_\lambda$. Finally, undoing the unitary twist gives $\rho_{\pi,\lambda}=\rho_{\pi^\circ,\lambda}\otimes\chi_\ell^{\omega/2}$, so the multiplier is $\chi_\ell^{\omega+5}$ and $w=\omega+5$ is odd. Thus, $\rho_{\pi,\lambda}$ is realized as $\rho_{\pi,\lambda}:G_{\Q}\rightarrow\GSp_6(E_\lambda)$.
\end{proof}

Having established that the image of $\rho_{\pi,\lambda}$ lies in $\GSp_6(E_\lambda)$, we now study its residual image using the classification of maximal subgroups of finite symplectic similitude groups, in the spirit of \cite{Dieulefait2001} and \cite{DieulefaitZenteno}.


\subsection{The finite-group reduction}\label{sec:finite}

Let $\rho_{\pi,\lambda}$ be as in Proposition~\ref{prop:automatic-symplectic} and let $\bar\rho_{\pi,\lambda}$ denote its semisimplified residual representation, which is absolutely irreducible for all sufficiently large $\lambda$ \cite[Theorem~1.4(ii)]{Hui}. By \cite[\S2.1, p.~539]{BLGGT}, the residual representation $\bar\rho_{\pi,\lambda}$ is symplectic. Moreover, when $\bar\rho_{\pi,\lambda}$ is absolute irreducibility, the alternating pairing may be chosen over the residue field $k_\lambda$ of $E_\lambda$. Thus, up to conjugation, we have
\[
 \bar\rho_{\pi,\lambda}:G_\Q\longrightarrow\GSp_6(k_\lambda).
\]
From now on, we exclude the finitely many places where absolute irreducibility fails. Following the strategy of \cite{Dieulefait2001, DieulefaitZenteno}, we study the possible residual images by means of the classification of maximal subgroups of finite symplectic groups. 

We follow the terminology and notation of Bray--Holt--Roney-Dougal \cite{BHRD}. Let $k$ be a finite field of odd characteristic. Put $S=\PSp_6(k)$ and $G=\PGSp_6(k)$, and recall that $S$ is a normal subgroup of $G$ of index two. When studying a subgroup $\Gamma$ of $G$ not containing $S$, we distinguish two cases, in order to apply the results of [loc.cit.].
\begin{itemize}
\item If $\Gamma\subset S$, we consider a maximal subgroup of $S$ containing $\Gamma$.
\item If $\Gamma\not\subset S$, we consider a maximal subgroup of $G$ containing $\Gamma$, which is necessarily different from $S$.
\end{itemize}
In both cases, the possibilities are described by \cite[Tables~8.28--8.29 and \S8.1]{BHRD}, taking into account the diagonal extensions and novelty maximal subgroups. This leads to the following reduction.

\begin{proposition}\label{prop:BHRD}
Let $k$ be a finite field of order $q$ and sufficiently large odd characteristic, and let
\[
 \Gamma\subseteq\PGSp_6(k)
\]
be a subgroup whose full inverse image in $\GSp_6(k)$ acts absolutely irreducibly on the natural module. 
Assume that $k$ is minimal among the finite subfields of $\overline{\F}_\ell$ over which $\Gamma$ can be conjugated in $\PGSp_6(\overline{\F}_\ell)$ into a projective symplectic similitude group.
If $\Gamma$ does not contain $\PSp_6(k)$, then, up to conjugacy in $\PGSp_6(k)$, it is contained in a proper subgroup of one of the following types:
\begin{enumerate}
\item \label{BHRD-I}
the projectivization of one of the following imprimitive or extension-field subgroups:
\[
 \Sp_2(k)^3:S_3,\qquad \GL_3(k).2,\qquad
 \Sp_2(\F_{q^3}):3,\qquad \GU_3(k).2,
\]
or one of their possible diagonal extensions in $\PGSp_6(k)$;
\item \label{BHRD-T}
the tensor-product subgroup
\[
 P(\GSp_2(k)\otimes\GO_3(k));
\]
\item \label{BHRD-S}
the projective image of $\GL_2(k)$ under $\Sym^5\std$;
\item \label{BHRD-B}
a subgroup whose order is bounded independent of the characteristic of $k$.
\end{enumerate}
\end{proposition}

\begin{proof}
We start by inspecting the entries of \cite[Table~8.28]{BHRD} in odd characteristic. The class $\mathcal C_1$ groups are reducible. The $\mathcal C_2$ entries are $\Sp_2(k)^3:S_3$ and $\GL_3(k).2$, and the $\mathcal C_3$ entries are  $\Sp_2(\F_{q^3}):3$ and $\GU_3(k).2$. These give $\ref{BHRD-I}$, while the relevant $\mathcal C_4$ entry gives $\ref{BHRD-T}$. These conclusions remain valid for the possible diagonal extensions, since they preserve the corresponding geometric structures over the algebraic closure. By \cite[\S2.2.5]{BHRD}, the subgroups in class $\mathcal C_5$ are, up to scalars, stabilizers of symplectic spaces over proper subfields $k'\subsetneq k$. Thus, including their possible diagonal extensions, they are projectively conjugate to subgroups of $\PGSp_6(k')$, contradicting the minimality of $k$. Therefore, class $\mathcal C_5$ is excluded by minimality of $k$. There are no relevant $\mathcal C_6$ or $\mathcal C_7$ entries, while the orthogonal subgroups in class $\mathcal C_8$ occur only in characteristic two.

It remains to inspect class $\mathcal{S}$ described in \cite[Table~8.29]{BHRD}. In odd characteristic, the cross-characteristic entries are almost-simple groups whose projective orders are uniformly bounded. The same holds for the novelty subgroups marked $N1$ in the table. Hence all these groups are covered by \ref{BHRD-B}. The only unbounded family in class $\mathcal S$ in odd characteristic is $\SL_2(k)$ acting through $\Sym^5\std$, with $\ell\geq 7$; see \cite[Proposition~5.3.6(i), Theorem~5.11.7]{BHRD}. Moreover, its diagonal extension is the projective image of $\GL_2(k)$ under $\Sym^5$. Then, this gives \ref{BHRD-S}.
\end{proof}

We now use the arithmetic properties of our compatible system to examine each of these possibilities, starting with the imprimitive and extension-field cases.


\subsection{Tame inertia and residual imprimitivity}\label{sec:tame}

We begin with a consequence of Fontaine-Laffaille theory \cite[Th\'eor\`eme~5.3]{FontaineLaffaille} that will be used repeatedly. In particular, it will allow us to rule out alternatives $\ref{BHRD-I}$ and $\ref{BHRD-B}$ of Proposition~\ref{prop:BHRD}.

\begin{lemma}\label{lem:tame}
Let $h$ be the difference between the largest and smallest Hodge-Tate weights of $\rho_{\pi,\lambda}$. For all sufficiently large $\ell$, the six characters occurring in
\[
 \left(\bar\rho_{\pi,\lambda}|_{I_\ell}\right)^{\mathrm{ss}}
\]
are pairwise distinct, and for any two distinct characters $\psi,\psi'$ we have
\[
 \operatorname{ord}(\psi/\psi')\geq\frac{\ell-1}{h}.
\]
In particular, the order of the projective image of inertia tends to infinity with $\ell$.
\end{lemma}

\begin{proof}
As we know, after a fixed Tate twist, we may assume that the Hodge-Tate weights lie in an interval $[0,h]$ independent of $\lambda$. For $\ell>h+1$, the Fontaine-Laffaille description of inertial weights \cite[Definition~2.1.3 and Theorem~1.0.1]{Bartlett}, translated to our positive Hodge-Tate convention, identifies the multiset of base-$\ell$ digits of one representative exponent from each irreducible local constituent (counted with multiplicity) with the normalized Hodge-Tate weights. Each constituent contributes a Frobenius orbit of distinct characters. Two constituents sharing a character would have the same orbit and hence the same multiset of digits, contrary to regularity. Thus the six inertia characters are pairwise distinct.

Choose a common niveau $N$ for the tame characters and write
\[
 \frac{\psi}{\psi'}=\theta_N^D,
 \qquad
 D=d_0+d_1\ell+\cdots+d_{N-1}\ell^{N-1},
\]
where $\theta_N$ is a fundamental character of niveau $N$. For compatible fundamental characters, we have
\[
 \theta_m=\theta_N^{(\ell^N-1)/(\ell^m-1)}
 \qquad\text{when }m\mid N.
\]
Thus passing to a common niveau amounts to periodically repeating the base-$\ell$ digits of the exponents, and since these digits lie in $[0,h]$, their differences satisfy $|d_i|\leq h$.

Let $t$ be the order of $\psi/\psi'$. Since $\psi\neq\psi'$, we have $D\not\equiv 0\pmod{\ell^N-1}$. Moreover, since $\theta_N$ has order $\ell^N-1$ and $(\psi/\psi')^t=1$, we have $\ell^N-1\mid tD$. Thus
\[
 \ell^N-1
 \leq t|D|
 \leq th(1+\ell+\cdots+\ell^{N-1})
 =\frac{th}{\ell-1}(\ell^N-1).
\]
Consequently, $t\geq(\ell-1)/h$. In particular, the order of every nontrivial ratio tends to infinity with $\ell$.

Finally, choose $g\in I_\ell$ such that $(\psi/\psi')(g)$ has order $t$. If $\bar\rho_{\pi,\lambda}(g)^m$ is scalar, then $\chi(g)^m=\chi'(g)^m$, since semisimplification preserves the eigenvalues of each element. Hence $t\mid m$, and the projective order of $\bar\rho_{\pi,\lambda}(g)$ is divisible by $t$. Thus the order of the projective image of inertia tends to infinity with $\ell$.
\end{proof}

As an immediate consequence, we obtain the following.

\begin{corollary}\label{cor:bounded}
For all sufficiently large $\lambda$, the projective residual image $\bar\rho_{\pi,\lambda}^{\mathrm{proj}}(G_{\mathbb Q})$ of $\rho_{\pi,\lambda}$ cannot be contained in a subgroup of type~\ref{BHRD-B} of Proposition~\ref{prop:BHRD}.
\end{corollary}

We now combine Lemma~\ref{lem:tame} with the level-one assumption to rule out the imprimitive and extension-field cases.

\begin{lemma}
\label{lem:no-imprimitive}
For all sufficiently large $\lambda$, the projective residual image $\bar\rho_{\pi,\lambda}^{\mathrm{proj}}(G_{\mathbb Q})$ cannot be contained in any of the imprimitive or extension-field subgroups listed in alternative~\ref{BHRD-I} of Proposition~\ref{prop:BHRD}.
\end{lemma}

\begin{proof}
Suppose that $\bar\rho_{\pi,\lambda}^{\mathrm{proj}}(G_{\mathbb Q})$ is contained in one of the subgroups listed in alternative $\ref{BHRD-I}$ of Proposition~\ref{prop:BHRD}.

In the imprimitive cases ($\Sp_2(k)^3:S_3$ and $\GL_3(k).2$), including their diagonal extensions, absolute irreducibility forces $G_{\Q}$ to act transitively on the blocks. Then, the resulting permutation quotient is a nontrivial subgroup of $C_2$ or $S_3$. In the extension-field groups ($\Sp_2(\F_{q^3}):3$ and $\GU_3(k).2$), the subgroup obtained by removing the terminal semilinear factor becomes reducible after extension of scalars to $\overline{k}$. Their diagonal extensions preserve the same decompositions over the algebraic closure. Thus absolute irreducibility again forces a nontrivial quotient of order $3$ or $2$, respectively. In every case we obtain a surjective homomorphism
\[
 \varphi_\lambda:G_{\Q}\twoheadrightarrow P_\lambda,
 \qquad P_\lambda\in\{C_2,C_3,S_3\}.
\]
For $p\neq\ell$, this quotient is unramified at $p$ by Theorem~\ref{thm:galois-system}.

We claim that it is also unramified at $\ell$ for sufficiently large $\ell$. Since $\ell>3$, wild inertia maps trivially to $P_\lambda$. Then, as the image of the tame inertia in $P_\lambda$ is cyclic, if it is nontrivial, its order is $r=2$ or $3$. Consider an orbit of $r$ summands $U_0,\ldots,U_{r-1}$ under this cyclic quotient, and let $U$ be their $I_\ell$-stable direct sum. Let $\psi$ be a faithful character of the cyclic quotient, and number the summands so that $g\in I_\ell$ sends $U_j$ to $U_{j+a(g)}$, with $\psi(g)=\zeta^{a(g)}$, where $\zeta$ is a primitive $r$-th root of unity. Let $T\in\GL(U)$ be the operator defined by
$T|_{U_j}:=\zeta^j\operatorname{Id}_{U_j}$. Then, for every $g\in I_\ell$, it satisfies
\[
 T\bar\rho_{\pi,\lambda}(g)T^{-1}
 =\psi(g)\bar\rho_{\pi,\lambda}(g)
\]
on $U$. Hence $U\simeq U\otimes\psi$ as $I_\ell$-representations, and consequently $U^{\mathrm{ss}}\simeq U^{\mathrm{ss}}\otimes\psi$. Thus any character $\chi$ occurring in $U^{\mathrm{ss}}$ is accompanied by $\chi\psi$. Both characters occur in the semisimplification of the restriction of $\bar\rho_{\pi,\lambda}$ to inertia, and their ratio has order $r$, contradicting Lemma~\ref{lem:tame} for sufficiently large $\ell$. Therefore the quotient is unramified at $\ell$ too.

Therefore, the finite Galois extension cut out by $\ker\varphi_\lambda$ is unramified at every finite prime. By Minkowski's discriminant theorem, such an extension of $\Q$ must be trivial. Hence $\varphi_\lambda$ is trivial, a contradiction.
\end{proof}

Combining Corollary~\ref{cor:bounded} and Lemma~\ref{lem:no-imprimitive}, we conclude that, for all sufficiently large $\lambda$, if the projective residual image
$\bar\rho_{\pi,\lambda}^{\mathrm{proj}}(G_{\mathbb Q})$ does not contain $\PSp_6(k)$, then it must be contained in a subgroup of the tensor-product type $\ref{BHRD-T}$ or the symmetric-power type $\ref{BHRD-S}$ of Proposition~\ref{prop:BHRD}.


\subsection{Non-genuine automorphic representations}
\label{sec:origin}

The two remaining possibilities for the projective residual image suggest the two functorial constructions described in \S \ref{sub:Funtorial}, which motivate the following definition.

\begin{definition}\label{def:genuine}
A level-one RAESDC automorphic representation $\pi$ of $\GL_6(\A_\Q)$ is called \emph{genuine} if its unitary normalization $\pi^\circ$ is neither of the form
\begin{align}
 \pi^\circ&\simeq\Sym^5(\pi_f),
 \tag{G1}\label{eq:genuine-sym5}\\
 \pi^\circ&\simeq\pi_{f_1}\boxtimes\Sym^2(\pi_{f_2}),
 \tag{G2}\label{eq:genuine-tensor}
\end{align}
where $f,f_1,f_2$ are normalized level-one cuspidal eigenforms.
\end{definition}

Now, we show that if the projective residual image is contained in a subgroup of tensor-product or symmetric-power type for infinitely many $\lambda$, then $\pi$ is not genuine. As in \cite{Dieulefait2001, DieulefaitZenteno}, the main strategy is to use Serre's modularity theorem to relate the odd residual two-dimensional factors to a finite set of modular forms and then recover a factorization in characteristic zero. The case in which one of the tensor factors is even requires a separate argument in characteristic zero.

The following lemma provides the required finiteness result.

\begin{lemma}
\label{lem:bounded-serre} Let $\mathcal{R}_\pi$ be the compatible system of Galois representations $\rho_{\pi,\lambda}$ associated to $\pi$ as in Theorem~\ref{thm:galois-system}. For all sufficiently large $\lambda$, let
\[
 \bar\sigma_\lambda:G_{\Q}\longrightarrow
 \GL_2(\overline{\F}_\ell)
\]
be an absolutely irreducible odd representation, unramified outside $\ell$, whose projectivization occurs as a factor in either a residual $\Sym^5$ factorization or a residual $\std\otimes\Sym^2\std$ factorization of $\bar\rho_{\pi,\lambda}^{\mathrm{proj}}$. Then, after a suitable cyclotomic twist, $\bar\sigma_\lambda$ arises from a normalized level-one cuspidal eigenform. Moreover, this eigenform can be chosen from a finite set depending on $\pi$ but independent of $\lambda$.
\end{lemma}

\begin{proof}
Let $h$ be as in Lemma~\ref{lem:tame} and recall that, after a fixed Tate twist, the Hodge-Tate weights of $\rho_{\pi,\lambda}$ lie in $[0,h]$. Since the Hodge-Tate weights of $\End(\rho_{\pi,\lambda})$ are differences of those of $\rho_{\pi,\lambda}$, they lie in $[-h,h]$. In both the symmetric-fifth and tensor-product cases, the adjoint representation $\Ad^0(\bar\sigma_\lambda)$ embeds in $\operatorname{End}(\bar\rho_{\pi,\lambda})$.
In the symmetric-fifth case, this follows from the
differential
\[
 \mathfrak{sl}_2\longrightarrow
 \operatorname{End}(\Sym^5\std),
\]
while in the tensor-product case we use the maps
\[
 X\longmapsto X\otimes I,
 \qquad
 Y\longmapsto I\otimes d\Sym^2(Y).
\]
These maps are equivariant for the corresponding conjugation actions, and their injectivity follows from the simplicity of $\mathfrak{sl}_2$ and the fact that they are nonzero for $\ell>5$.

Since $\bar\rho_{\pi,\lambda}$ is absolutely irreducible, $\End(\bar\rho_{\pi,\lambda})$ is the reduction of the endomorphisms of a stable lattice in $\rho_{\pi,\lambda}$. In particular,
\[
 \End(\bar\rho_{\pi,\lambda})\otimes\chi_\ell^h
\]
has a crystalline lift with Hodge-Tate weights in $[0,2h]$, which lie in the classical Fontaine-Laffaille range for $\ell>2h+1$. Since the essential image of the Fontaine-Laffaille functor is closed under subquotients \cite[\S2.3]{GHLS}, it follows that $\Ad^0(\bar\sigma_\lambda)$, restricted to $G_{\Q_\ell}$, admits a Fontaine-Laffaille lift.

By Lemma~\ref{lem:tame}, the six characters occurring in $\left(\bar\rho_{\pi,\lambda}|_{I_\ell}\right)^{\mathrm{ss}}$ are pairwise distinct. Consequently, the two characters occurring in $\left(\bar\sigma_\lambda|_{I_\ell}\right)^{\mathrm{ss}}$ are also distinct, since otherwise the symmetric-power or tensor-product construction would produce repeated characters. 
Let $\delta$ be the ratio of the two inertia characters of $\bar\sigma_\lambda$. We distinguish two cases according to whether these characters have niveau one or niveau two. In niveau one, the two characters are of the form $\chi_\ell^u$ and $\chi_\ell^v$, so that $\delta=\chi_\ell^{u-v}$. Since $\delta$ occurs in $\Ad^0(\bar\sigma_\lambda)$, the Fontaine-Laffaille bound established above gives $\delta=\chi_\ell^d$ with $0< \vert d \vert \leq h$. Thus, after a suitable cyclotomic twist, the two characters become $1$ and $\chi_\ell^a$, with $1\leq a\leq h$.

In niveau two, the two characters are of the form $\theta_2^m$ and $\theta_2^{\ell m}$, where $\theta_2$ is a fundamental character of niveau two. Thus
$\delta=\theta_2^{m(1-\ell)}$. The Fontaine-Laffaille bound on the adjoint representation gives $\delta=\theta_2^{d_0+\ell d_1}$, $ \vert d_i \vert \leq h$, where we repeat the digits at niveau two if necessary. Since $\theta_2$ has order $\ell^2-1$, we have $m(1-\ell)\equiv d_0+\ell d_1\pmod{\ell^2-1}$. Reducing modulo $\ell-1$, we obtain $d_0+d_1\equiv 0\pmod{\ell-1}$. Since $\ell>2h+1$, it follows that $d_0=-d_1$, and hence $m\equiv d_0\pmod{\ell+1}$. Since $\theta_2^{\ell+1}=\chi_\ell$, a cyclotomic twist replaces $m$ by $d_0$. If $d_0=-a<0$, a further twist by $\chi_\ell^a$ gives the conjugate pair with positive
exponent $a$. Thus, in either case, the two characters become $\theta_2^a$ and $\theta_2^{\ell a}$, with $1\leq a\leq h$. The niveau-two case corresponds to a locally irreducible representation, whereas in the niveau-one case the representation is locally reducible.

In the niveau-one case, we must also control the orientation of a nonsplit local extension. Write
\[
 \bar\sigma_\lambda|_{G_{\Q_\ell}}
 =
 \begin{pmatrix}
  \alpha & u\\
  0 & \beta
 \end{pmatrix},
\]
and $(\alpha/\beta)|_{I_\ell}=\chi_\ell^d$, $0< \vert d \vert \leq h$. Let $U$ be the subspace of upper-triangular trace-zero matrices in $\Ad^0(\bar\sigma_\lambda)$. Under the conjugation action, $U$ is isomorphic to $\bar\sigma_\lambda|_{G_{\Q_\ell}}\otimes\beta^{-1}$. Indeed, in the basis $(-2E_{12},\operatorname{diag}(1,-1))$, the action on $U$ is given by $\left(\begin{smallmatrix}\alpha / \beta &u / \beta \\0& 1 \end{smallmatrix}\right)$.
We now use the covariant Fontaine-Laffaille convention of \cite[\S2.3]{GHLS}, in which $\HT(\chi_\ell)=-1$. In this convention, the Hodge-Tate weights of
$\End(\rho_{\pi,\lambda})\otimes\chi_\ell^{-h}$ lie in $[0,2h]$. Consequently, $U\otimes\chi_\ell^{-h}$ corresponds to an extension of rank-one Fontaine-Laffaille
modules with subobject weight $s=h-d$ and quotient weight $t=h$.
Suppose that $d<0$, so that $s>t$. Let $M$ be the corresponding residual Fontaine-Laffaille module. Choose an adapted basis $e_1,e_2$, with $e_1$ spanning
the subobject, so that
\[
 \operatorname{Fil}^i M=
 \begin{cases}
  M & \text{if } i\leq t,\\
  \langle e_1\rangle & \text{if } t<i\leq s,\\
  0 & \text{if } i>s.
 \end{cases}
\]
The Frobenius maps satisfy $\varphi_s(e_1)=Ae_1$, $\varphi_t(e_2)=Be_2+Ce_1$ (with $A,B\neq 0$) and $\varphi_t(e_1)=0$. Since the base field is $\Q_\ell$, these maps are linear over the residual coefficient field. Replacing $e_2$ by $e_2+(C/B)e_1$ produces a filtered Frobenius-stable complement to the subobject.
By exactness and full faithfulness of the Fontaine-Laffaille functor, the corresponding Galois extension splits. 
Thus, if the original extension is nonsplit, we must have $d>0$. After a suitable cyclotomic twist, the stable line and the quotient have inertia characters $\chi_\ell^d$ and $1$, respectively.

Since $U$ admits a Fontaine-Laffaille lift, it is peu ramifi\'ee with respect to its line filtration by \cite[Proposition~2.3.1]{GHLS}. The same holds for $\bar\sigma_\lambda|_{G_{\Q_\ell}}$, since this property is invariant under twists by characters. The classical tr\`es-ramifi\'ee exception can occur only if $\alpha/\beta=\chi_\ell$ on $G_{\Q_\ell}$ \cite[\S2.4]{Serre1987}. In this case, the generalized notion of peu ramification agrees with the classical one by \cite[Example~2.1.4(1)]{GHLS}, so the exception is excluded.

Finally, Serre's weight recipe \cite[\S\S2.2--2.4]{Serre1987} now gives weight $a+1$ in each of the normalized cases. Thus, after a suitable cyclotomic twist, the Serre weight of $\bar\sigma_\lambda$ lies in $[2,h+1]$. Moreover, since $\bar\sigma_\lambda$ is unramified outside $\ell$, its Serre level is one. By Serre's modularity theorem \cite[Theorem~1.1]{KhareWintenbergerI}, the twisted representation arises from a normalized level-one cuspidal eigenform of weight at most $h+1$. There are only finitely many such eigenforms, including their Galois conjugates, and since $h$ depends only on $\pi$, the assertion follows.
\end{proof}

We next show that cyclotomic twists occurring in residual isomorphisms for infinitely many $\lambda$ can be replaced by a fixed Tate twist in characteristic zero.

\begin{lemma}
\label{lem:scalar-rigidity}
Let $\{V_\lambda\}_\lambda$ and $\{W_\lambda\}_\lambda$ be two compatible systems of representations of $G_\Q$ of the same dimension $n$ in the sense of Serre (see \cite[\S2.4]{Hui}), defined over a common number field. Assume that both systems are crystalline at $\ell$ for all sufficiently large $\lambda$ and have uniformly bounded Hodge-Tate weights. Suppose that
\[
 \bar V_\lambda^{\mathrm{ss}}\simeq
 \bar W_\lambda^{\mathrm{ss}}
 \otimes\bar\chi_\ell^{s_\lambda}
\]
for infinitely many $\lambda$. Then there exists an integer $s$, independent of $\lambda$, such that
\[
 V_\lambda^{\mathrm{ss}}\simeq
 W_\lambda^{\mathrm{ss}}\otimes\chi_\ell^s
\]
for every $\lambda$, after extending scalars to an algebraic closure.
\end{lemma}

\begin{proof}
After fixed Tate twists, and adjusting the exponents $s_\lambda$ accordingly, we may assume that the Hodge-Tate weights of $V_\lambda$ and $W_\lambda$ lie in $[0,h_V]$ and $[0,h_W]$, respectively, for some fixed nonnegative integers $h_V$ and $h_W$.
Moreover, discard the finitely many places with $\ell\leq h_V+h_W+1$, and put $N=\operatorname{lcm}(1,\ldots,n)$ and $S_N=\frac{\ell^N-1}{\ell-1}$.

Since the irreducible local constituents have dimension at most $n$, we may express all tame inertia characters at niveau $N$. By Fontaine-Laffaille theory, each tame inertia character of $\bar V_\lambda^{\mathrm{ss}}$ (resp. $\bar W_\lambda^{\mathrm{ss}}$) has an exponent $A=a_0+a_1 \ell + \cdots + a_{N-1}\ell^{N-1}$ (resp. $B=b_0+b_1 \ell + \cdots + b_{N-1}\ell^{N-1}$)  where $0\leq a_j\leq h_V$ and $0\leq b_j\leq h_W$.
Choose a pair of tame inertia characters $\theta_N^A$ and $\theta_N^B$ matched by the given cyclotomic twist, where $\theta_N$ is a fundamental character of niveau $N$. Since $\bar\chi_\ell|_{I_\ell}=\theta_N^{S_N}$, we have 
\[
A-B\equiv s_\lambda S_N\pmod{\ell^N-1}.
\]
But $-h_WS_N\leq A-B\leq h_VS_N$, then $A-B=t_\lambda S_N$ for some integer $t_\lambda$ satisfying $-h_W\leq t_\lambda\leq h_V$ and
$t_\lambda\equiv s_\lambda\pmod{\ell-1}$.
Since only finitely many integers $t_\lambda$ are possible, one of them occurs for infinitely many $\lambda$. Undoing the initial Tate twists merely shifts this fixed
integer by a constant.
Thus there exists an integer $s$ such that 
\[
\bar V_\lambda^{\mathrm{ss}}\simeq \bar W_\lambda^{\mathrm{ss}}\otimes\bar\chi_\ell^s
\] 
for infinitely many $\lambda$. By compatibility, for every prime outside a fixed finite set, the Frobenius characteristic polynomials of $V_\lambda$ and $W_\lambda\otimes\chi_\ell^s$ are congruent modulo infinitely many places of the common coefficient field and hence are equal. Then, Chebotarev and Brauer-Nesbitt give the asserted isomorphisms.
\end{proof}

With these two lemmas at our disposal, we now examine the symmetric-fifth and tensor-product cases separately.


\subsubsection{The symmetric-fifth case}

\begin{proposition}\label{prop:sym5-origin}
Suppose that, for infinitely many $\lambda$, the projective residual image $\bar\rho_{\pi,\lambda}^{\mathrm{proj}}(G_{\mathbb Q})$ is contained in a subgroup of type $\ref{BHRD-S}$ of Proposition~\ref{prop:BHRD}. Then there exists a normalized level-one cuspidal eigenform $f$ such that
\[
 \pi^\circ\simeq\Sym^5(\pi_f).
\]
In particular, $\pi$ is not genuine.
\end{proposition}

\begin{proof}
After enlarging the residue field, for every $\lambda$ in an infinite set, there is a projective representation
\[
 \widetilde\sigma_\lambda:G_{\Q}\longrightarrow
 \PGL_2(\overline{\F}_\ell)
\]
such that
\begin{equation}
 \bar\rho_{\pi,\lambda}^{\mathrm{proj}}
 \simeq \Sym^5(\widetilde\sigma_\lambda).
 \label{eq:sym5-projective}
\end{equation}
For $\ell>5$, the projective symmetric-fifth representation is faithful, so $\widetilde\sigma_\lambda$ is unramified outside $\ell$. By Tate's lifting theorem \cite[Theorem~4.18]{Hui}, we may choose a linear lift
\[
 \bar\sigma_\lambda:G_{\Q}\longrightarrow
 \GL_2(\overline{\F}_\ell)
\]
of $\widetilde\sigma_\lambda$ which is unramified outside $\ell$. Since the projectivizations of $\bar\rho_{\pi,\lambda}$ and $\Sym^5(\bar\sigma_\lambda)$ are isomorphic, there exists a scalar character $\bar\chi_\lambda$ such that
\begin{equation}
 \bar\rho_{\pi,\lambda}
 \simeq\Sym^5(\bar\sigma_\lambda)\otimes\bar\chi_\lambda.
 \label{eq:sym5-residual-linear}
\end{equation}

The lift $\bar\sigma_\lambda$ is absolutely irreducible, since an invariant line would give an invariant line in its fifth symmetric power, contradicting the absolute
irreducibility of $\bar\rho_{\pi,\lambda}$. Recall that, $\det(\Sym^5\bar\sigma_\lambda) = (\det\bar\sigma_\lambda)^{15}$, and that by Proposition~\ref{prop:automatic-symplectic}, we have $\det\bar\rho_{\pi,\lambda}=\bar\chi_\ell^{3w}$, where $w=a_1+a_6+5$ is odd. 
Evaluating determinants in \eqref{eq:sym5-residual-linear} at the complex conjugation $c$, and noting that $\bar\chi_\lambda(c)^6=1$, we obtain $-1=\bar\chi_\ell^{3w}(c)   = \det\bar\sigma_\lambda(c)$. Thus, $\bar\sigma_\lambda$ is odd.

By Lemma~\ref{lem:bounded-serre}, after passing to an infinite subset $S$ of places, we may choose a normalized level-one cuspidal eigenform $f$. Enlarging the coefficient field to contain the Hecke field of $f$ and choosing places above the original ones, we have $\bar\sigma_\lambda\otimes\bar\chi_\ell^{t_\lambda}
 \simeq\bar\rho_{f,\lambda}$ for every $\lambda \in S$, where the cyclotomic exponent $t_\lambda$ may depend on $\lambda$.
Absorbing the cyclotomic twist into the scalar character in \eqref{eq:sym5-residual-linear}, we obtain
\[
 \bar\rho_{\pi,\lambda}
 \simeq\Sym^5(\bar\rho_{f,\lambda})
 \otimes\bar\chi_\ell^{s_\lambda},
\]
since the resulting scalar character is unramified outside $\ell$ and hence is a power of $\bar\chi_\ell$ by Kronecker-Weber.
Applying Lemma~\ref{lem:scalar-rigidity} to the compatible
systems $\mathcal{R}_\pi$ and $\Sym^5(\mathcal{R}_f)$,
we obtain
\begin{equation}
 \rho_{\pi,\lambda}
 \simeq\Sym^5(\rho_{f,\lambda})\otimes\chi_\ell^s
\label{eq:syms}
\end{equation}
for every $\lambda$ and some fixed integer $s$. Here we use that the Galois representation $\rho_{f,\lambda}$ attached to $f$ by Deligne \cite{Deligne} is semisimple, and hence its symmetric power $\Sym^5(\rho_{f,\lambda})$ is semisimple, since the Zariski closure of the image of $\rho_{f,\lambda}$ is reductive.
By the symmetric fifth power functoriality \cite[Corollary 1.3]{ClozelThorneII} \cite[Theorem 1.1]{Dieulefait} (see also \cite[Theorem A]{NewtonThorneI}), $\Sym^5(\pi_f)$ is a unitary cuspidal automorphic representation of $\GL_6(\A_\Q)$.
Let $k$ be the weight of $f$ and let $\alpha_p,\beta_p$ be the eigenvalues of $\rho_{f,\lambda}(\Frob_p)$ for $p\neq\ell$. The Satake parameters of $\pi_{f,p}$ are
$p^{-(k-1)/2}\alpha_p$, and $p^{-(k-1)/2}\beta_p$. On the other hand, by property $iii$ of Theorem~\ref{thm:galois-system}, the Satake parameters of $\pi_p$ are
$p^{s-5/2}\alpha_p^{5-j}\beta_p^j$, $0\leq j\leq 5$. Then, comparing these parameters and applying strong multiplicity one, we obtain
\[
 \pi\simeq\Sym^5(\pi_f)\otimes|\det|^{-5(k-2)/2-s},
\]
and taking the unitary normalization gives $\pi^\circ\simeq\Sym^5(\pi_f)$. Thus $\pi$ is not genuine.
\end{proof}


\subsubsection{The odd tensor case}

Suppose that $\bar\rho_{\pi,\lambda}^{\mathrm{proj}}(G_{\Q})$ falls under alternative $\ref{BHRD-T}$ of Proposition~\ref{prop:BHRD}. Then, the three-dimensional factor takes values projectively in $\operatorname{PGO}_3$. In odd characteristic, we have $\operatorname{PGO}_3\simeq\SO_3\simeq\PGL_2$, where the first identification follows from the fact that every orthogonal similitude in odd dimension has a unique special orthogonal representative in its projective class, and the second is given by the adjoint representation, which is projectively the symmetric square. Thus the projective residual representation admits a factorization
\begin{equation}
 \bar\rho_{\pi,\lambda}^{\mathrm{proj}}
 \simeq
 \widetilde\sigma_{1,\lambda}\otimes
 \Sym^2(\widetilde\sigma_{2,\lambda}),
 \label{eq:tensor-residual}
\end{equation}
where
\[
 \widetilde\sigma_{i,\lambda}:G_{\Q}\longrightarrow
 \PGL_2(\overline{\F}_\ell),\qquad i=1,2.
\]
The projective tensor embedding is faithful, then both factors are unramified outside $\ell$. By Tate's lifting theorem \cite[Theorem~4.18]{Hui}, they admit linear lifts $\bar\sigma_{i,\lambda}$ unramified outside $\ell$, and
\[
 \bar\rho_{\pi,\lambda}\simeq
 \bar\sigma_{1,\lambda}\otimes
 \Sym^2(\bar\sigma_{2,\lambda})\otimes\bar\chi_\lambda
\]
for some character $\bar\chi_\lambda$.

We first establish some elementary properties of residual tensor factors that will be used throughout the tensor-product case.

\begin{lemma}
\label{lem:residual-tensor-nondihedral}
Let $\ell>3$ and let $V$ be a six-dimensional absolutely irreducible representation of $G_{\Q}$ over $\overline{\F}_\ell$ of the form
\[
 V\simeq V_1\otimes\Sym^2(V_2)\otimes\chi,
\]
where $V_1$ and $V_2$ are two-dimensional representations and $\chi$ is a character. Then $V_1$, $V_2$, and $\Sym^2(V_2)$ are absolutely irreducible. In particular, $V_2$ is not of dihedral type. Moreover, if $\det V(c)=-1$ for a complex conjugation $c$, then $V_1$ is odd.
\end{lemma}

\begin{proof}
The absolute irreducibility of $V$ implies that of $V_1$ and $\Sym^2(V_2)$, since any proper nonzero stable subspace of either factor would give one of $V$. Moreover, a stable line in $V_2$ would give a stable line in $\Sym^2(V_2)$.

If $V_2$ were dihedral, it would admit a decomposition into two lines $L_1,L_2$ permuted by $G_{\Q}$. The line $L_1L_2$ in $\Sym^2(V_2)$ would then be
$G_{\Q}$-stable, a contradiction.

Finally, taking determinants gives $\det V=(\det V_1)^3(\det V_2)^6\chi^6$. Since $c^2=1$, we obtain $\det V_1(c)=\det V(c)=-1$. Thus $V_1$ is odd.
\end{proof}

Recall that, in our setting, $\det\bar\rho_{\pi,\lambda} =\bar\chi_\ell^{3w}$, with $w=a_1+a_6+5$ odd. Hence the first projective factor in \eqref{eq:tensor-residual} is always odd. We first treat the case in which the second factor is also odd, following the strategy of the proof of Proposition~\ref{prop:sym5-origin}.

\begin{lemma}
\label{lem:odd-tensor-serre}
Suppose that for infinitely many $\lambda$, $\bar\rho_{\pi,\lambda}^{\mathrm{proj}}$ admits a factorization as in \eqref{eq:tensor-residual} in which both projective factors are odd. Then
\[
 \pi^\circ\simeq
 \pi_{f_1}\boxtimes\Sym^2(\pi_{f_2}),
\]
where $f_1$ and $f_2$ are normalized level-one cuspidal Hecke eigenforms.
\end{lemma}

\begin{proof}
First, we discard the finitely many $\lambda$ for which $\bar\rho_{\pi,\lambda}$ is not absolutely irreducible or $\ell\leq 5$. Since both projective factors are unramified outside $\ell$, Tate's lifting theorem \cite[Theorem~4.18]{Hui} provides linear lifts $\bar\sigma_{i,\lambda}$ unramified outside $\ell$. Thus, we obtain
\[
 \bar\rho_{\pi,\lambda}\simeq
 \bar\sigma_{1,\lambda}\otimes
 \Sym^2(\bar\sigma_{2,\lambda})
 \otimes\bar\chi_\ell^{r_\lambda}.
\]
By Lemma~\ref{lem:residual-tensor-nondihedral}, both lifts are absolutely irreducible, and they are odd by hypothesis.
By Lemma~\ref{lem:bounded-serre}, after passing to an infinite subset and extending the coefficient field with the compatible places above the original ones, we obtain two fixed normalized level-one cuspidal eigenforms $f_1,f_2$ such that $\bar\sigma_{i,\lambda}\otimes \bar\chi_\ell^{t_{i,\lambda}} \simeq\bar\rho_{f_i,\lambda}$, $i=1,2$. Absorbing the cyclotomic twists into the scalar character, we obtain
\[
 \bar\rho_{\pi,\lambda}\simeq
 \bar\rho_{f_1,\lambda}\otimes
 \Sym^2(\bar\rho_{f_2,\lambda})
 \otimes\bar\chi_\ell^{s_\lambda},
\]
where $s_\lambda=r_\lambda-t_{1,\lambda}-2t_{2,\lambda}$.
Lemma~\ref{lem:scalar-rigidity} yields an identity of compatible systems
\begin{equation}
 \rho_{\pi,\lambda}\simeq
 \rho_{f_1,\lambda}\otimes
 \Sym^2(\rho_{f_2,\lambda})\otimes\chi_\ell^s,
 \label{eq:tensor-compatible}
\end{equation}
for a fixed integer $s$, using semisimplicity of the tensor construction.

A nontrivial self-twist of $\pi_{f_2}$ would be quadratic by comparison of central characters and unramified at every finite prime by local Langlands. Since no such character exists over $\Q$, Gelbart-Jacquet \cite[Theorem~9.3]{GelbartJacquet} ensures that $\Sym^2(\pi_{f_2})$ is cuspidal. By Kim--Shahidi \cite[Theorem~A]{KimShahidi}, the functorial product $\pi_{f_1}\boxtimes\Sym^2(\pi_{f_2})$ is an isobaric automorphic representation of $\GL_6(\A_{\Q})$.

Let $d_i=k_i-1$, where $k_i$ is the weight of $f_i$, and recall that $w=a_1+a_6+5$. Since $\det\rho_{\pi,\lambda}=\chi_\ell^{3w}$ and $\det\rho_{f_i,\lambda}=\chi_\ell^{d_i}$, comparing determinants in \eqref{eq:tensor-compatible} gives $3w=3d_1+6d_2+6s$ and $s=\frac{w-d_1-2d_2}{2}$.
Write $S_p(\sigma)$ for the Satake parameter of an automorphic representation $\sigma$ unramified at $p$. By property $iii$ of Theorem~\ref{thm:galois-system}  and the unitary normalization of $\pi$, we have, for $p\neq\ell$, $S_p(\pi^\circ) =p^{-w/2} [\rho_{\pi,\lambda}(\Frob_p)]^{\mathrm{ss}}$, whereas the Deligne normalization gives $S_p(\pi_{f_i}) =p^{-d_i/2} [\rho_{f_i,\lambda}(\Frob_p)]^{\mathrm{ss}}$, $i=1,2$.
Here the Frobenius conjugacy classes are viewed over $\C$ via the chosen identification of coefficient fields. Consequently,
\begin{align*}
 S_p(\pi^\circ)
 &=p^{s-w/2}
   [\rho_{f_1,\lambda}(\Frob_p)]^ {\mathrm{ss}}
   \otimes
   \Sym^2([\rho_{f_2,\lambda}(\Frob_p)]^{\mathrm{ss}})\\
 &=S_p(\pi_{f_1})\otimes\Sym^2(S_p(\pi_{f_2})) \\
 &=S_p(\pi_{f_1}\boxtimes\Sym^2(\pi_{f_2})).
\end{align*}
Then, by uniqueness of isobaric decomposition \cite[Theorem~4.4]{JacquetShalikaI}, we conclude that $\pi^\circ\simeq\pi_{f_1}\boxtimes\Sym^2(\pi_{f_2})$.
\end{proof}


\subsubsection{The even tensor case}

It remains to treat the case in which the second residual factor is even. To overcome this parity obstruction, we pass to characteristic zero by studying the algebraic monodromy groups of the compatible system $\mathcal{R}_\pi$. 
Recall that the algebraic monodromy group of $\rho_{\pi,\lambda}$ is the Zariski closure
\[
 G_\lambda:=
 \overline{\rho_{\pi,\lambda}(G_\Q)}^{\,\mathrm{Zar}}
 \subseteq\GL_{6,\overline E_\lambda}.
\]
By semisimplicity, its identity component $G_\lambda^\circ$ is reductive, and by Proposition~\ref{prop:automatic-symplectic}, we have $G_\lambda\subseteq\GSp_6$ and $(G_\lambda^\circ)^{\mathrm{der}}\subseteq\Sp_6$.
The following lemma determines, up to central isogeny, the possible types of the derived monodromy groups and their representations under the assumption of persistent residual tensor containment.

\begin{lemma}
\label{lem:spectral-monodromy}
Suppose that for infinitely many $\lambda$, $\bar\rho_{\pi,\lambda}^{\mathrm{proj}}(G_\Q)$ is contained in a subgroup of type~\ref{BHRD-T} of Proposition~\ref{prop:BHRD}. Then, for all sufficiently large $\lambda$, the simply connected cover of $(G_\lambda^\circ)^{\mathrm{der}}$, together with its induced six-dimensional representation, is of one of the following types:
\[
 (\SL_2,\Sym^5\std),\qquad
 (\SL_2\times\SL_2,\std\otimes\Sym^2\std).
\]
\end{lemma}

\begin{proof}
We first show that the algebraic monodromy groups $G_\lambda$ are connected. By Serre's theorem on component groups \cite[Theorem~2.4(i) and Remark~2.5]{Hui}, there exists a finite Galois extension $K^{\mathrm{conn}}/\Q$, independent of $\lambda$, such that
$\Gal(K^{\mathrm{conn}}/\Q)
\simeq G_\lambda/G_\lambda^\circ.$
For any prime $p$, choosing $\lambda\nmid p$ and using that $\rho_{\pi,\lambda}$ is unramified at $p$ by Theorem \ref{thm:galois-system}, we see that $K^{\mathrm{conn}}/\Q$ is unramified at $p$. Hence $K^{\mathrm{conn}}=\Q$ by Minkowski's discriminant theorem, and $G_\lambda$ is connected for every $\lambda$.

By \cite[Theorem~1.4(i)]{Hui}, $\rho_{\pi,\lambda}$ is absolutely irreducible for all sufficiently large $\lambda$. For such $\lambda$, the derived group $G_\lambda^{\mathrm{der}}$ also acts irreducibly, since $G_\lambda=Z(G_\lambda)^\circ G_\lambda^{\mathrm{der}}$ and the center acts by scalars by Schur's lemma.

We now exploit a spectral relation satisfied by every element of the tensor subgroup. Consider the polynomial
\[
 \Phi(X_1,\ldots,X_6)=
 \prod_{\substack{i,j,k\in\{1,\ldots,6\}\\
                 i,j,k\ \mathrm{distinct}}}
 (X_iX_k-X_j^2).
\]
This is a homogeneous symmetric polynomial with integer coefficients, hence a polynomial in the elementary symmetric functions. It vanishes on the eigenvalues of every element of the tensor subgroup, since, up to a common scalar, these have the form $au^2,\ auv,\ av^2,\ bu^2,\ buv,\ bv^2$, and $(au^2)(av^2)=(auv)^2$.
For each prime $p$, let $P_p(T)\in E[T]$ be the common Frobenius characteristic polynomial of the $E$-rational compatible system of Theorem \ref{thm:galois-system}. Evaluating $\Phi$ on the roots of $P_p(T)$ gives an element of $E$ whose reduction vanishes at infinitely many places $\lambda\nmid p$, by hypothesis. Then, this element is zero.  Since $\Phi$ defines a conjugation-invariant regular function on $\GL_6$, continuity and Chebotarev's density theorem imply that it vanishes on $\rho_{\pi,\lambda}(G_\Q)$, and hence on its Zariski closure $G_\lambda$, for every $\lambda$.

This excludes the possibility that $G_\lambda^{\mathrm{der}}=\Sp_6$. Indeed, the torus element of $\Sp_6$ with eigenvalues $2$, $3$, $5$, $2^{-1}$, $3^{-1}$, $5^{-1}$ does not satisfy the above spectral relation: the corresponding valuation vectors at $2,3,5$ are the six signed coordinate vectors, none of which is the midpoint of two others. On the other hand, this relation does not exclude the symmetric fifth power, whose eigenvalues $t^{\pm5},t^{\pm3},t^{\pm1}$ also arise from the tensor construction with eigenvalue pairs $t^{\pm3}$ and $t^{\pm1}$.

Since $G_\lambda^{\mathrm{der}}$ acts irreducibly and preserves a nondegenerate alternating form, the non-self-dual entries in \cite[Table~1]{Hui} are excluded, as is the standard representation of $\SO_6$, which is orthogonal rather than symplectic by Schur's lemma. Thus, passing to the simply connected cover, the only possibilities are
\[
 (\Sp_6,\std),\qquad
 (\SL_2,\Sym^5\std),\qquad
 (\SL_2\times\SL_2,\std\otimes\Sym^2\std).
\]
The first possibility has already been excluded, which proves the lemma.
\end{proof}

We now show that in the tensorial monodromy case one can recover geometric tensor factors whose reductions yield a projective residual tensor factorization.

\begin{lemma}
\label{lem:geometric-tensor-factors}
Suppose that $G_\lambda$ is connected and acts irreducibly, and that the simply connected cover of $G_\lambda^{\mathrm{der}}$ (together with its induced six-dimensional representation) is of type $(\SL_2\times\SL_2,\std\otimes\Sym^2\std)$.
Then there exist geometric representations $ \sigma_{i,\lambda}:G_\Q \rightarrow  \GL_2(\overline\Q_\ell)$, $i=1,2$, both with distinct Hodge-Tate weights, such that
\begin{equation}
 \rho_{\pi,\lambda}\simeq
 \sigma_{1,\lambda}\otimes\Ad^0(\sigma_{2,\lambda}).
 \label{eq:geometric-tensor-char-zero}
\end{equation}
Moreover, if $\bar\rho_{\pi,\lambda}$ is absolutely irreducible, then
\begin{equation}
 \bar\rho_{\pi,\lambda}^{\mathrm{proj}}
 \simeq
 \widetilde\sigma_{1,\lambda} \otimes
 \Sym^2(\widetilde \sigma_{2,\lambda}).
 \label{eq:geometric-tensor}
\end{equation}
where $\widetilde\sigma_{i,\lambda} := \bar\sigma_{i,\lambda}^{\mathrm{proj}}$.
\end{lemma}

\begin{proof}
By Schur's lemma, the connected center of $G_\lambda$ acts by scalars. Since the similitude character $\chi_\ell^w$ has infinite image and is trivial on
$G_\lambda^{\mathrm{der}}$, the connected center is the full scalar torus. Consequently, the faithful algebraic representation
\[
 \GL_2\times\PGL_2\longrightarrow\GL_6,\qquad
 (A,[B])\longmapsto A\otimes\Ad^0([B])
\]
identifies $\GL_2\times\PGL_2$ with $G_\lambda$ up to conjugacy, since its image contains both the derived group and the scalar torus and is generated by them. The two algebraic projections thus give representations 
\[
\sigma_{1,\lambda}:G_\Q\longrightarrow \GL_2(\overline\Q_\ell), \qquad \sigma'_{2,\lambda}:G_\Q\longrightarrow \PGL_2(\overline\Q_\ell),
\] 
such that $\rho_{\pi,\lambda}\simeq \sigma_{1,\lambda}\otimes \Ad^0(\sigma'_{2,\lambda})$.

By Theorem \ref{thm:galois-system}, both factors are unramified outside $\ell$. The representation $\Ad^0(\sigma'_{2,\lambda})$ occurs in
$\operatorname{End}(\rho_{\pi,\lambda})$ via the differential of the second factor, while $\sigma_{1,\lambda}$ occurs in $\rho_{\pi,\lambda}\otimes
 \Ad^0(\sigma'_{2,\lambda})^\vee$.
Since crystalline representations are closed under tensor products, duals and subquotients, property $i$ of Theorem \ref{thm:galois-system} implies that both representations are crystalline. Moreover, every algebraic representation of $\PGL_2$ is a subquotient of a finite direct sum of tensor powers of its adjoint representation. Hence $\sigma'_{2,\lambda}$ is geometric and has Zariski-dense image in $\PGL_2$.

Since $\Q$ has only one embedding and every irreducible algebraic representation of $\PGL_2$ is self-dual, the Hodge-Tate symmetries of \cite[Hypothesis~3.2.4]{Patrikis} are satisfied. Moreover, the obstruction classes to geometric lifting are automatically independent of the embedding of $\Q$.
Applying \cite[Corollary~3.2.8 and Remark~3.2.9]{Patrikis} to the central torus quotient $\GL_2\to\PGL_2$, we obtain a geometric lift
\[
 \sigma_{2,\lambda}:G_\Q\longrightarrow
 \GL_2(\overline\Q_\ell)
\]
of $\sigma'_{2,\lambda}$, which gives the factorization \eqref{eq:geometric-tensor-char-zero}. The regularity of $\rho_{\pi,\lambda}$ forces both $\sigma_{1,\lambda}$ and $\sigma_{2,\lambda}$ to have distinct Hodge-Tate weights, since otherwise the six-dimensional tensor product would have repeated weights.

Over a suitable finite coefficient extension, choose stable lattices $M_i$ for $\sigma_{i,\lambda}$, $i=1,2$. By \eqref{eq:geometric-tensor-char-zero}, the lattice
$ M_1\otimes\Sym^2 M_2\otimes(\det M_2)^{-1}$
is stable under $\rho_{\pi,\lambda}$. Its reduction has semisimplification isomorphic to $\bar\rho_{\pi,\lambda}$. Since the latter is absolutely irreducible, the reduction itself is absolutely irreducible and we obtain
\[
 \bar\rho_{\pi,\lambda}\simeq
 \bar\sigma_{1,\lambda}\otimes
 \Sym^2(\bar\sigma_{2,\lambda})
 \otimes(\det\bar\sigma_{2,\lambda})^{-1}.
\]
Finally, projectivizing gives \eqref{eq:geometric-tensor}.
\end{proof}

Note that the residual tensor factors obtained in this Lemma need not be identified with those originally arising from Proposition~\ref{prop:BHRD}.

To apply Calegari's theorem \cite[Theorem~1.1]{CalegariFMII}, we need the following elementary consequence of the level-one hypothesis.

\begin{lemma}
\label{lem:local-parity}
Let $\ell>2$, and let
\[
 \widetilde\sigma:
 G_{\Q}\longrightarrow\PGL_2(\overline{\F}_\ell)
\]
be unramified outside $\ell$ and projectively even (i.e., $\widetilde\sigma(c)=1$ for a complex conjugation $c$). Then, no linear lift of $\widetilde\sigma \vert_{G_{\Q_\ell}}$ is isomorphic to a twist of a representation of the form
\[
 \begin{pmatrix}
  \bar\chi_\ell & *\\
  0 & 1
 \end{pmatrix}.
\]
\end{lemma}

\begin{proof}
Suppose, on the contrary, that $\widetilde\sigma \vert _{G_{\Q_\ell}}$ admits a linear lift of the displayed form, up to a character twist. Removing the twist, we obtain a local lift with determinant $\bar\chi_\ell$. At every prime $p\neq\ell$, we choose an unramified local lift, which exists by the ramification
hypothesis. By Tate's lifting theorem
\cite[Theorem~4.18]{Hui}, there exists a global lift
$\bar\sigma:G_{\Q}\longrightarrow
 \GL_2(\overline{\F}_\ell)$
unramified outside $\ell$ and satisfying $\det\bar\sigma \vert_{I_\ell} =\bar\chi_\ell \vert_{I_\ell}$. Thus $\det\bar\sigma\,\bar\chi_\ell^{-1}$ is unramified at every finite prime, and hence trivial by Minkowski's discriminant theorem.
On the other hand, projective evenness implies that $\bar\sigma(c)$ is scalar. Since $c^2=1$, we obtain
$1=\det\bar\sigma(c)=\bar\chi_\ell(c)=-1$,
a contradiction.
\end{proof}

Combining the residual argument with the preceding results in characteristic zero, we obtain the following proposition.

\begin{proposition}
\label{prop:tensor-origin}
Suppose that for infinitely many $\lambda$, $\bar\rho_{\pi,\lambda}^{\mathrm{proj}}(G_{\Q})$ is contained in a subgroup of type~\ref{BHRD-T} of Proposition~\ref{prop:BHRD}. Then
\[
 \pi^\circ\simeq
 \pi_{f_1}\boxtimes\Sym^2(\pi_{f_2}),
\]
where $f_1$ and $f_2$ are normalized level-one cuspidal Hecke eigenforms.
\end{proposition}

\begin{proof}
Let $\Lambda$ be an infinite set of places satisfying the hypothesis. Discarding finitely many places, we may assume that $\bar\rho_{\pi,\lambda}$ is absolutely
irreducible and $\ell>7$ for every $\lambda\in\Lambda$. For each $\lambda\in\Lambda$, choose projective residual factors as in \eqref{eq:tensor-residual}. By Lemma~\ref{lem:residual-tensor-nondihedral}, the first factor is odd. If the second factor is odd for infinitely many $\lambda\in\Lambda$, Lemma~\ref{lem:odd-tensor-serre} gives the desired conclusion. We may therefore assume, after replacing $\Lambda$ by an infinite subset, that the second factor is even for every $\lambda\in\Lambda$.

By Lemma~\ref{lem:spectral-monodromy}, after discarding finitely many places from $\Lambda$, the derived monodromy group, together with its six-dimensional representation, is of symmetric-fifth or tensorial type for every $\lambda\in\Lambda$. We first rule out the possibility that the symmetric-fifth type occurs for infinitely many $\lambda\in\Lambda$.

Suppose that the symmetric-fifth type occurs for infinitely many $\lambda\in\Lambda$. As in the proof of Lemma~\ref{lem:geometric-tensor-factors}, the connected center of $G_\lambda$ is the full scalar torus. The faithful algebraic representation
\[
 \GL_2\longrightarrow\GL_6,\qquad
 A\longmapsto(\det A)^{-2}\Sym^5(A)
\]
identifies $\GL_2$ with $G_\lambda$ up to conjugacy, since its image contains both the derived group and the scalar torus and is generated by them. Composing with its inverse gives a continuous representation $\sigma_\lambda:G_\Q\rightarrow \GL_2(\overline\Q_\ell)$
such that
\[
 \rho_{\pi,\lambda}\simeq
 \Sym^5(\sigma_\lambda)\otimes
 (\det\sigma_\lambda)^{-2}.
\]
Stable-lattice reduction and absolute residual irreducibility then give  $\bar\rho_{\pi,\lambda}^{\mathrm{proj}} \simeq\Sym^5(\widehat\sigma_\lambda)$. Therefore, the argument in the proof of Proposition~\ref{prop:sym5-origin} gives that $\pi^\circ\simeq\Sym^5(\pi_f)$ for some normalized level-one cuspidal Hecke eigenform $f$.
By \eqref{eq:syms}, we have
$\rho_{\pi,\lambda}\simeq
 \Sym^5(\rho_{f,\lambda})\otimes\chi_\ell^s$
for every $\lambda$ and a fixed integer $s$. By absolute residual irreducibility, stable-lattice reduction gives
\[
 \bar\rho_{\pi,\lambda}\simeq
 \Sym^5(\bar\rho_{f,\lambda})\otimes\bar\chi_\ell^s
\]
for every $\lambda\in\Lambda$. By \cite[Lemma~5.3]{Ribet1975}, the residual image of $f$ contains a nontrivial unipotent element for all sufficiently large $\lambda$. Since $\ell>5$, its fifth symmetric power has a single Jordan block of size six.
On the other hand, every projective element of order $\ell$ in the tensor subgroup has a unipotent representative of the form $U_1\otimes\Sym^2(U_2)$, where $U_1$ and $U_2$ are unipotent. Writing $U_1=I+N_1$ and $\Sym^2(U_2)=I+N_2$, we have $N_1^2=N_2^3=0$, and hence
\[
 \big(U_1\otimes\Sym^2(U_2)-I\big)^4=0.
\]
Thus no such element has a Jordan block of size six, contradicting the residual tensor containment for $\lambda\in\Lambda$. Therefore, after discarding finitely many places from $\Lambda$, the monodromy is tensorial for every $\lambda\in\Lambda$.

Now, fix $\lambda\in\Lambda$. Lemma~\ref{lem:geometric-tensor-factors} gives geometric representations $\sigma_{1,\lambda}$ and $\sigma_{2,\lambda}$ satisfying \eqref{eq:geometric-tensor-char-zero} and \eqref{eq:geometric-tensor}. By Lemma~\ref{lem:residual-tensor-nondihedral}, the first residual factor is odd. We claim that the second is also odd.
Suppose that $\sigma_{2,\lambda}$ is even. Since $\ell>2$, its residual projectivization $\widetilde\sigma_{2,\lambda}$ is
projectively even. We verify the hypotheses of \cite[Theorem~1.1]{CalegariFMII}.
First, $\sigma_{2,\lambda}$ is geometric with distinct Hodge--Tate weights, and hence is potentially semistable at $\ell$ by the $p$-adic monodromy theorem \cite[Théorème 5.19]{Berger}.
Second, Lemma~\ref{lem:residual-tensor-nondihedral} ensures that $\bar\sigma_{2,\lambda}$ is absolutely irreducible and not of dihedral type.
Finally, by the faithfulness of the projective tensor embedding in \eqref{eq:geometric-tensor}, $\widetilde\sigma_{2,\lambda}$ is unramified outside $\ell$.
Lemma~\ref{lem:local-parity} therefore excludes the exceptional local case in condition~(3) of Calegari's theorem.
It follows that $\sigma_{2,\lambda}$ is modular and hence odd, a contradiction. Thus $\sigma_{2,\lambda}$ is odd, and so is its residual projectivization, since $\ell>2$.
Since $\lambda\in\Lambda$ was arbitrary, we have obtained a projective residual tensor factorization with both factors odd for infinitely many $\lambda$.
Therefore, Lemma~\ref{lem:odd-tensor-serre} gives
\[
 \pi^\circ\simeq
 \pi_{f_1}\boxtimes\Sym^2(\pi_{f_2}),
\]
for some normalized level-one cuspidal Hecke eigenforms $f_1$ and $f_2$.
\end{proof}

Having examined all the exceptional alternatives of Proposition~\ref{prop:BHRD}, we are now ready to prove our main large-image theorem.


\subsection{The large-image theorem}
\label{sec:large-image}

We first establish the existence of a unique minimal projective field of definition.
Let $F$ be the $\ell$-power Frobenius acting on $\PGSp_6(\overline{\F}_\ell)$. The integers $m$ for which $F^m\circ \bar\rho_{\pi,\lambda}^{\mathrm{proj}}$ is
conjugate to $\bar\rho_{\pi,\lambda}^{\mathrm{proj}}$ in $\PGSp_6(\overline{\F}_\ell)$ form a nonzero subgroup $f\Z$ of $\Z$, since $\bar\rho_{\pi,\lambda}^{\mathrm{proj}}$ has finite image. Choose $A$ such that 
$$F^f(\bar\rho_{\pi,\lambda}^{\mathrm{proj}}(g))=A \bar\rho_{\pi,\lambda}^{\mathrm{proj}} (g)A^{-1}$$ 
for all $g\in G_\Q$.
Since $\PGSp_6$ is connected, Lang's theorem \cite[Corollary to Theorem~1]{Lang1956} gives an element $B$ such that $A=F^f(B)^{-1}B$. Thus $B \bar\rho_{\pi,\lambda}^{\mathrm{proj}} B^{-1}$ is fixed by $F^f$ and hence takes values in $\PGSp_6(\F_{\ell^f})$.
Conversely, any realization over $\F_{\ell^e}$ by conjugation in $\PGSp_6(\overline{\F}_\ell)$ implies that $f\mid e$. Consequently,
\[
 k_0=k_0(\lambda):=\F_{\ell^f}
\]
is the unique smallest field over which $\bar\rho_{\pi,\lambda}$ admits a realization by conjugation in $\PGSp_6(\overline{\F}_\ell)$, which we call \emph{the minimal projective field of definition}. With this notation, we obtain our main result.

\begin{theorem}
\label{thm:genuine}
Let $\pi$ be a genuine level-one RAESDC automorphic representation of $\GL_6(\A_\Q)$. Then, for all but finitely many $\lambda$, the projective residual image $\bar\rho_{\pi,\lambda}^{\mathrm{proj}}(G_\Q)$ is conjugate in $\PGSp_6(\overline{\F}_\ell)$ to either
\[
 \PSp_6(k_0)\qquad\text{or}\qquad\PGSp_6(k_0),
\]
where $k_0=k_0(\lambda)$ is the minimal projective field of definition.
\end{theorem}

\begin{proof}
For all sufficiently large $\lambda$, the residual representation $\bar\rho_{\pi,\lambda}$ is absolutely irreducible and symplectically polarized. Let $\Gamma_\lambda\subseteq\PGSp_6(k_0)$ be a realization of its projective image over the minimal projective field of definition $k_0$. Then Proposition~\ref{prop:BHRD} applies to $\Gamma_\lambda$. Lemma~\ref{lem:no-imprimitive} and corollary~\ref{cor:bounded} exclude alternatives $\ref{BHRD-I}$ and $\ref{BHRD-B}$, respectively, for all sufficiently large $\lambda$.
Since $\pi$ is genuine, Propositions~\ref{prop:tensor-origin} and~\ref{prop:sym5-origin} imply that neither alternative $\ref{BHRD-T}$ nor $\ref{BHRD-S}$ can occur for infinitely many $\lambda$. Consequently, for all but finitely many $\lambda$,
\[
 \PSp_6(k_0)\subseteq\Gamma_\lambda
 \subseteq\PGSp_6(k_0).
\]
Since $\PSp_6(k_0)$ has index two in $\PGSp_6(k_0)$, the assertion follows.
\end{proof}


\section{A practical criterion and examples}

We now derive a practical criterion for genuineness in terms of Hodge--Tate weights and apply our large-image theorem to the seven level-one representations of $\PGL_6$ of motivic weight $23$ classified by Chenevier-Ta\"ibi \cite[Theorem~3(iii)]{ChenevierTaibi}.


\subsection{A weight criterion for genuineness}
\label{sec:weightcriterion}

Let $h_1<\cdots<h_6$ be the Hodge--Tate weights of $\rho_{\pi,\lambda}$. By Theorem \ref{thm:galois-system}.$ii$ and Proposition~\ref{prop:automatic-symplectic}, we have that $h_i+h_{7-i}=w$, where $w=a_1+a_6+5$ is odd. Moreover, taking $w_i=h_{7-i}-h_i$, $i=1,2,3$, we have that $w_1>w_2>w_3>0$ are odd integers. Then we define the centered Hodge-Tate weights of $\rho_{\pi,\lambda}$ as
\[
 \left\{
 \pm\frac{w_1}{2},\
 \pm\frac{w_2}{2},\
 \pm\frac{w_3}{2}
 \right\},
\]
and we call 
\[
 (w_1,w_2,w_3)=
 (a_1-a_6+5,\ a_2-a_5+3,\ a_3-a_4+1).
\]
the \emph{centered positive weight triple} of $\pi$. This triple is invariant under algebraic character twists, and $w_1=h_6 - h_1 = h$ is the
Hodge-Tate amplitude. 
The following proposition gives necessary conditions on the centered positive weight triple for $\pi$ to be non-genuine.

\begin{proposition}
\label{prop:genuine-criterion}
Let $\pi$ be a level-one RAESDC automorphic representation of $\GL_6(\A_\Q)$ with centered positive weight triple $(w_1,w_2,w_3)$. If $\pi$ is not genuine, then at least one of the following conditions holds:
\begin{enumerate}
\item There exists a positive integer $d$ such that
\begin{equation}
 (w_1,w_2,w_3)=d(5,3,1),
\end{equation}
and $S_{d+1}(\SL_2(\Z))\ne0$.
\item There exist positive integers $d_1,d_2$ such that
\begin{equation}
 \{w_1,w_2,w_3\}
 =\{d_1+2d_2,d_1,|d_1-2d_2|\},
 \label{eq:tensor-weights}
\end{equation}
with $S_{d_i+1}(\SL_2(\Z))\ne0$ for $i=1,2$.
\end{enumerate}
Consequently, if neither condition holds, then $\pi$ is genuine and Theorem~\ref{thm:genuine} applies.
\end{proposition}

\begin{proof}
Suppose that $\pi$ is not genuine. The comparison of Satake parameters in the proofs of Proposition~\ref{prop:sym5-origin} and Lemma~\ref{lem:odd-tensor-serre}, together with Chebotarev's density theorem and the Brauer--Nesbitt theorem, shows that the corresponding Galois realizations are, up to Tate twist,
\[
 \Sym^5(\rho_{f,\lambda})
 \quad\text{or}\quad
 \rho_{f_1,\lambda}\otimes\Sym^2(\rho_{f_2,\lambda}),
\]
respectively. Such twists disappear upon centering the Hodge-Tate weights.
In the symmetric-fifth case, put $d=k-1$, where $k$ is the classical weight of $f$. The centered Hodge-Tate weights are
\[
 \left\{\pm\frac{5d}{2},\
 \pm\frac{3d}{2},\
 \pm\frac{d}{2}\right\},
\]
which gives $i$.
In the tensor-product case, put $d_i=k_i-1$, where $k_i$ is the classical weight of $f_i$. The centered Hodge-Tate weights are the pairwise sums of $\{\pm d_1/2\}$ and $\{-d_2,0,d_2\}$, namely
\[
 \left\{
 \pm\frac{d_1+2d_2}{2},\
 \pm\frac{d_1}{2},\
 \pm\frac{d_1-2d_2}{2}
 \right\},
\]
which gives $ii$. The nonvanishing conditions in $i$ and $ii$ follow from the level-one hypotheses on the modular factors.
The last assertion follows from Definition~\ref{def:genuine} and Theorem~\ref{thm:genuine}.
\end{proof}

In $ii$, the only candidates are
\[
 d_1\in\{w_2,w_3\},\qquad d_2=\frac{w_1-d_1}{2},
\]
since $w_1=d_1+2d_2$. Ordering the two smaller weights in \eqref{eq:tensor-weights} shows that at least one of the following relations must hold:
\begin{equation}
 w_1+w_3=2w_2,\qquad
 w_1=w_2+2w_3,\qquad
 w_1=2w_2+w_3.
 \label{eq:tensor-relations}
\end{equation}
Since $i$ also implies the first relation, the failure of all three relations is enough for genuineness.

Additionally, the nonexistence of level-one cusp forms of certain weights yields the following uniform criterion.

\begin{corollary}
\label{cor:small-weight}
Every level-one RAESDC automorphic representation of $\GL_6(\A_\Q)$ with $w_1<37$ is genuine. In particular, Theorem~\ref{thm:genuine} applies.
\end{corollary}

\begin{proof}
Recall that $S_k(1)=\Delta M_{k-12}(1)$ and $M_*(1)= \C[E_4,E_6]$. In particular, $S_k(1)=0$ for $k<12$ and for $k=14$.
In case $i$ of Proposition~\ref{prop:genuine-criterion}, we must have $d\geq11$, and hence $w_1\geq55$.
In case $ii$, regularity forces $d_1\ne d_2$, since otherwise \eqref{eq:tensor-weights} would give repeated weights. Thus $d_1,d_2\geq11$, with at least one of them being at least $15$. Consequently, $w_1=d_1+2d_2\geq37$.
Therefore, if $w_1<37$, neither case can occur and $\pi$ is genuine.
\end{proof}


\subsection{The seven motivic-weight-23 representations}
\label{sec:examples}

By Chenevier-Ta\"ibi \cite[Theorem~3(iii)]{ChenevierTaibi}, there are exactly seven level-one regular algebraic cuspidal automorphic representations of $\PGL_6/\Q$ of motivic weight $23$. They are all self-dual of symplectic type and uniquely determined by their weights. Their centered positive weight triples are
\begin{equation}\label{eq:seven}
\begin{gathered}
 (23,13,5),\ (23,15,3),\ (23,15,7),\ (23,17,5),\\
 (23,17,9),\ (23,19,3),\ (23,19,11).
\end{gathered}
\end{equation}
We denote the representation corresponding to $(23,v,u)$ by $\Delta_{23,v,u}$.

For each $\Pi=\Delta_{23,v,u}$, we work with the motivic normalization $\pi=\Pi\otimes|\det|^{-9}$, so that
$\rho_{\pi,\lambda}\simeq
 \rho_{\Pi,\lambda}\otimes\chi_\ell^9$. 
The Hodge-Tate weights of the associated Galois representations are
\[
 \left\{0,\frac{23-v}{2},\frac{23-u}{2},
 \frac{23+u}{2},\frac{23+v}{2},23\right\}.
\]
By Proposition~\ref{prop:automatic-symplectic}, the similitude character is $\chi_\ell^{23}$. This normalization does not affect the projective images.
Since $w_1=23<37$, all seven representations are genuine by Corollary~\ref{cor:small-weight}.

To determine their projective residual images more precisely, we first establish the rationality of these representations and descend their residual Galois representations to the prime field.

\begin{proposition}
\label{prop:rational}
Let $\pi$ be the motivic normalization of any of the seven representations in \eqref{eq:seven}. Then, its field of rationality is $E(\pi) = \Q$. Moreover, for every sufficiently large prime $\ell$, the associated residual Galois representation admits a realization
\[
 \bar\rho_{\pi,\ell}:G_\Q\longrightarrow
 \GSp_6(\F_\ell)
\]
with multiplier $\bar\chi_\ell^{23}$.
\end{proposition}

\begin{proof}
Let $\sigma\in\operatorname{Aut}(\C)$. By \cite[Th\'eor\`eme 3.13]{Clozel1990}, the algebraic Galois conjugate of $\pi$ is a regular algebraic cuspidal automorphic representation $\pi^\sigma$ of level one with the same archimedean weights as $\pi$.  Moreover, its central character remains $\omega_\pi=|\cdot|^{-54}$, since $\omega_\Pi=1$, $\det(zI_6)=z^6$, and the finite components of $\omega_\pi$ are rational. Thus $\pi^\sigma\otimes|\det|^9$ is a level-one cuspidal algebraic automorphic representation of $\PGL_6/\Q$ with the same weights as $\Pi$. By the uniqueness assertion in \cite[Theorem~3(iii)]{ChenevierTaibi}, we have $\pi^\sigma\otimes|\det|^9\simeq\Pi$, and hence $\pi^\sigma\simeq\pi$. Therefore its field of rationality is $\Q$.

By local-global compatibility (Theorem \ref{thm:galois-system}.$iii$), the arithmetic Frobenius traces are eigenvalues of the first standard spherical Hecke operators
(with hyperspecial subgroup of volume one) and therefore belong to $E(\pi)=\Q$. By Chebotarev's density theorem, continuity and the existence of a stable lattice,
all traces of $\rho_{\pi,\lambda}$ lie in $\Q_\ell\cap\mathcal O_{E_\lambda}=\Z_\ell$. 
Consequently, 
$\operatorname{tr}(\bar\rho_{\pi,\lambda}(g))
 \in\F_\ell$
for all $g\in G_\Q$. 
For $\ell$ sufficiently large, $\bar\rho_{\pi,\lambda}$ is absolutely irreducible and takes values in $\GSp_6(\overline{\F}_\ell)$ with multiplier $\bar\chi_\ell^{23}$.
Let $F$ denote the $\ell$-power Frobenius. Since the traces of $\bar\rho_{\pi,\lambda}$ belong to $\F_\ell$, Newton's identities and the Brauer-Nesbitt theorem give
$F\circ\bar\rho_{\pi,\lambda}
 \simeq\bar\rho_{\pi,\lambda}$.
Thus there exists $A\in\GL_6(\overline{\F}_\ell)$ such that $F(\bar\rho_{\pi,\lambda}(g))=A\bar\rho_{\pi,\lambda}(g)A^{-1}$ for all $g\in G_\Q$.
Since both representations have the same multiplier, the alternating forms represented by the standard symplectic matrix $J$ and $A^tJA$ are compatible with $\bar\rho_{\pi,\lambda}$ and this multiplier. By Schur's lemma they are proportional, so $A\in\GSp_6(\overline{\F}_\ell)$.
By Lang's theorem, there exists $B\in\GSp_6(\overline{\F}_\ell)$ such that $A=F(B)^{-1}B$. Hence $B\bar\rho_{\pi,\lambda} B^{-1}$ is fixed by $F$, giving the desired realization over $\F_\ell$. Conjugation preserves the multiplier $\bar\chi_\ell^{23}$.
\end{proof}

We can now determine the projective residual images of all seven representations.

\begin{corollary}
\label{cor:seven-PGSp}
Let $\pi$ be the motivic normalization of any of the seven representations in \eqref{eq:seven}. Then, for every sufficiently large prime $\ell$,
\[
 \bar\rho_{\pi,\ell}^{\mathrm{proj}}(G_\Q)
 \simeq\PGSp_6(\F_\ell).
\]
\end{corollary}

\begin{proof}
By Proposition~\ref{prop:rational}, for every sufficiently large prime $\ell$, the residual representation admits a realization in $\GSp_6(\F_\ell)$ with multiplier $\bar\chi_\ell^{23}$. In particular, its minimal projective field of definition is $\F_\ell$. Since $\pi$ is genuine, Theorem~\ref{thm:genuine} gives $\bar\rho_{\pi,\ell}^{\mathrm{proj}}(G_\Q) \simeq\PSp_6(\F_\ell)$ or $\PGSp_6(\F_\ell)$.
The multiplier modulo squares induces the quotient map
\[
 \PGSp_6(\F_\ell)\longrightarrow
 \F_\ell^\times/(\F_\ell^\times)^2
\]
with kernel $\PSp_6(\F_\ell)$. Since $\bar\chi_\ell$ is surjective and $23$ is odd, the projective residual image surjects onto this quotient. The simplicity of $\PSp_6(\F_\ell)$ therefore excludes the first alternative, and the result follows.
\end{proof}


\subsection*{Acknowledgments}
The second author was partially supported by the SECIHTI Grant: Becas Nacionales para Estudios de Posgrado 2026.
The third author was partially supported by the SECIHTI Grants: CBF 2023-2024-224 and CBF-2025-I-797.


\subsection*{Statement on the Use of Generative AI}

Several of the main ideas underlying the proof of the main theorem were developed by the authors prior to the use of generative AI in this project. Subsequently,
ChatGPT (OpenAI) was used as a writing, editorial, and exploratory research aid. Its use included assistance in refining mathematical arguments, identifying potential gaps in the proofs, and ensuring consistency among the algebraic, unitary, and motivic normalizations used throughout the paper. It was also used to assist with the organization and presentation of the manuscript.
All mathematical statements, proofs, references, and conclusions appearing in the final manuscript were independently checked by the authors, who take full responsibility for the content of the paper.


\textsc{.\\ Universidad de Guadalajara \\
Centro Universitario de Ciencias Exactas e Ingenierías \\ 
Departamento de Matemáticas \\ 
Blvd. Gral. Marcelino García Barragán 1421 \\ C.P. 44430, Guadalajara, Jalisco, Mexico} \\
E-mail: \texttt{miriam.bocardo@academicos.udg.mx} \\
E-mail: \texttt{marcos.castro9134@alumnos.udg.mx}

\textsc{.\\ Universidad Autonoma Metropolitana - Unidad Iztapalapa \\ Departamento de Matemáticas, Edificio Anexo al T \\
Av San Rafael Atlixco 186, Col. Leyes de Reforma 1ª sección \\
C.P. 09310, Iztapalapa, Mexico City, Mexico.}\\
E-mail: \texttt{adrian.zenteno@xanum.uam.mx}


\begin{thebibliography}{80}

\bibitem{ADSW}
S.~Arias-de-Reyna, L.~Dieulefait, S.~W.~Shin and G.~Wiese,
\emph{Compatible systems of symplectic Galois representations and the inverse Galois problem III. Automorphic construction of compatible systems with suitable local properties},
Math. Ann. \textbf{361} (2015), 909--925.

\bibitem{Arthur}
J.~Arthur, 
\emph{The Endoscopic Classification of Representations: Orthogonal and Symplectic groups}, 
American Mathematical Society Colloquium Publications, vol. 61, American Mathematical Society, 2013.

\bibitem{BLGGT}
T.~Barnet-Lamb, T.~Gee, D.~Geraghty and R.~Taylor,
\emph{Potential automorphy and change of weight},
Ann. of Math. (2) \textbf{179} (2014), 501--609.

\bibitem{Bartlett}
R.~Bartlett, 
\emph{Inertial and Hodge--Tate weights of crystalline representations},
Math. Ann. \textbf{376} (2020), 645--681.

\bibitem{BellaicheChenevier}
J.~Bella\"iche and G.~Chenevier,
\emph{The sign of Galois representations attached to automorphic forms for unitary groups},
Compos. Math. \textbf{147} (2011), no.~5, 1337--1352.

\bibitem{Berger}
L.~Berger, \emph{Repr\'esentations $p$-adiques et \`equations diff\'erentielles},
Invent. Math. \textbf{148} (2002), 219--284.

\bibitem{BHRD}
J.~N.~Bray, D.~F.~Holt and C.~M.~Roney-Dougal,
\emph{The Maximal Subgroups of the Low-Dimensional Finite Classical Groups},
London Mathematical Society Lecture Note Series 407, Cambridge University Press, 2013.

\bibitem{CalegariFMII}
F.~Calegari,
\emph{Even Galois representations and the Fontaine--Mazur conjecture II},
J. Amer. Math. Soc. \textbf{25} (2012), no.~2, 533--554.

\bibitem{ChenevierTaibi}
G.~Chenevier and O.~Ta\"ibi,
\emph{Discrete series multiplicities for classical groups over $\mathbf Z$ and level 1 algebraic cusp forms},
Publ. Math. Inst. Hautes \'Etudes Sci. \textbf{131} (2020), 261--323.

\bibitem{Clozel1990}
L.~Clozel,
\emph{Motifs et formes automorphes: applications du principe de fonctorialit\'e},
in \emph{Automorphic Forms, Shimura Varieties, and $L$-functions}, Vol.~I, Perspect. Math. 10, Academic Press, 1990, 77--159.

\bibitem{ClozelThorneII}
L.~Clozel and J. A. Thorne, 
\emph{Level raising and symmetric power functoriality. {II}}. 
Ann. Math. (2) \textbf{181} (2015), No. 1, 303--359.

\bibitem{Deligne} 
P.~Deligne, 
\emph{Formes modulaires et repr\'esentations $l$-adiques}. 
S\'eminaire Bourbaki. Vol. 1968/69: Expos\'es 347--363, Exp. No. 355, 139-172, Lecture Notes in Math., 175, Springer, Berlin, 1971.

\bibitem{Dieulefait2001} 
L.~Dieulefait,
\emph{On the images of the Galois representations attached to genus 2 Siegel modular forms}.
J. Reine Angew. Math. \textbf{553} (2002), 183--200 

\bibitem{Dieulefait}, 
L.~Dieulefait,
\emph{Automorphy of {{\(\mathrm{Symm}^5(\mathrm{GL}(2))\)}} and base change}.
J. Math. Pures Appl. (9) \textbf{104} (2015), No. 4, 619--656.

\bibitem{DieulefaitZenteno}
L.~Dieulefait and A.~Zenteno,
\emph{On the images of the Galois representations attached to generic automorphic representations of $\GSp(4)$},
Ann. Sc. Norm. Super. Pisa Cl. Sci. (5) \textbf{20} (2020), no.~2, 635--655.

\bibitem{Dimitrov}
M.~Dimitrov,
\emph{Galois representations modulo $p$ and cohomology of Hilbert modular varieties},
Ann. Sci. \'Ecole Norm. Sup. (4) \textbf{38} (2005), no.~4, 505--551.

\bibitem{FontaineLaffaille}
J.-M.~Fontaine and G.~Laffaille,
\emph{Construction de repr\'esentations $p$-adiques},
Ann. Sci. \'Ecole Norm. Sup. (4) \textbf{15} (1982), 547--608.

\bibitem{GHLS}
T.~Gee, F.~Herzig, T.~Liu and D.~Savitt,
\emph{Potentially crystalline lifts of certain prescribed types},
Doc. Math. \textbf{22} (2017), 397--422.

\bibitem{GelbartJacquet}
S.~Gelbart and H.~Jacquet,
\emph{A relation between automorphic representations of $\mathrm{GL}(2)$ and $\mathrm{GL}(3)$},
Ann. Sci. \'Ecole Norm. Sup. (4) \textbf{11} (1978), no.~4, 471--542.

\bibitem{Hui}
C.-Y.~Hui,
\emph{Monodromy of subrepresentations and irreducibility of low degree automorphic Galois representations},
J. Lond. Math. Soc. (2) \textbf{108} (2023), 2436--2490.

\bibitem{JacquetShalikaI}
H.~Jacquet and J.~A.~Shalika,
\emph{On Euler products and the classification of automorphic representations. I},
Amer. J. Math. \textbf{103} (1981), 499--558.

\bibitem{KhareLarsenSavin}
C.~Khare, M.~Larsen and G.~Savin,
\emph{Functoriality and the inverse Galois problem},
Compos. Math. \textbf{144} (2008), no.~3, 541--564.

\bibitem{KhareWintenbergerI}
C.~Khare and J.-P.~Wintenberger,
\emph{Serre's modularity conjecture (I)},
Invent. Math. \textbf{178} (2009), no.~3, 485--504.

\bibitem{KimShahidi}
H.~H.~Kim and F.~Shahidi,
\emph{Functorial products for $\mathrm{GL}_2\times\mathrm{GL}_3$ and the symmetric cube for $\mathrm{GL}_2$},
Ann. of Math. (2) \textbf{155} (2002), no.~3, 837--893.

\bibitem{KumarKumariWeiss}
A.~Kumar, M.~Kumari and A.~Weiss,
\emph{On the Lang--Trotter conjecture for Siegel modular forms},
Mathematika \textbf{72} (2026), no.~3, e70108.

\bibitem{Lang1956}
S.~Lang,
\emph{Algebraic groups over finite fields},
Amer. J. Math. \textbf{78} (1956), 555--563.

\bibitem{Momose1981}
F.~Momose,
\emph{On the $\ell$-adic representations attached to modular forms},
J. Fac. Sci. Univ. Tokyo Sect. IA Math. \textbf{28} (1981), no.~1, 89--109.

\bibitem{NewtonThorneI}
J.~Newton and J.~A.~Thorne,
\emph{Symmetric power functoriality for holomorphic modular forms},
Publ. Math. Inst. Hautes \'Etudes Sci. \textbf{134} (2021), 1--116.

\bibitem{Patrikis}
S.~Patrikis,
\emph{Variations on a theorem of Tate},
Mem. Amer. Math. Soc. \textbf{258} (2019), no.~1238.

\bibitem{RamakrishnanGL3}
D.~Ramakrishnan,
\emph{An exercise concerning the selfdual cusp forms on $\mathrm{GL}(3)$},
Indian J. Pure Appl. Math. \textbf{45} (2014), no.~5, 777--785.

\bibitem{Ribet1975}
K.~A.~Ribet,
\emph{On $\ell$-adic representations attached to modular forms},
Invent. Math. \textbf{28} (1975), 245--275.

\bibitem{Ribet1985}
K.~A.~Ribet,
\emph{On $\ell$-adic representations attached to modular forms II},
Glasgow Math. J. \textbf{27} (1985), 185--194.

\bibitem{Serre1987}
J.-P.~Serre, \emph{Sur les repr\'esentations modulaires de degr\'e 2 de
$\operatorname{Gal}(\overline{\Q}/\Q)$}, Duke Math. J. \textbf{54} (1987), 179--230.

\bibitem{Weiss2022}
A.~Weiss,
\emph{On the images of Galois representations attached to low weight Siegel modular forms},
J. Lond. Math. Soc. (2) \textbf{106} (2022), no.~1, 358--387.

\bibitem{Zenteno2019}
A.~Zenteno,
\emph{On the images of the Galois representations attached to certain RAESDC
automorphic representations of $\mathrm{GL}_n(\mathbf A_{\mathbf Q})$},
Math. Res. Lett. \textbf{26} (2019), no.~3, 921--947.

\bibitem{Zenteno2023}
A.~Zenteno,
\emph{Galois representations with large image in the global Langlands correspondence},
To appear in Proceedings for the BIRS-CMO Workshop ``Langlands Program: Number Theory 
and Representation Theory" a volume in the Fields Institute Monographs (2026).
 
\end{thebibliography}
\end{document}